\documentclass[11pt,a4paper,reqno]{amsart}
\usepackage[margin=28mm,headheight=14pt,headsep=7mm]{geometry}
\usepackage{cmap}
\usepackage[T1]{fontenc}
\usepackage{lmodern,amsmath,amssymb,mathtools}
\usepackage[expansion=false]{microtype}
\usepackage[hidelinks,bookmarksnumbered]{hyperref}
\hypersetup{pdftitle={Rigidity for nonlinear Robin problems on Korányi balls in the Heisenberg group},pdfauthor={Shenghui Sun and Yuzhou Zhang}}
\numberwithin{equation}{section}
\allowdisplaybreaks[1]
\newtheorem{theorem}{Theorem}[section]
\newtheorem{lemma}[theorem]{Lemma}
\newtheorem{proposition}[theorem]{Proposition}
\newtheorem{corollary}[theorem]{Corollary}
\theoremstyle{remark}

\newcommand{\HH}{\mathbb H^n}
\newcommand{\RR}{\mathbb R}
\newcommand{\DeltaH}{\Delta_{\HH}}
\newcommand{\dd}{\,\mathrm d}
\newcommand{\FP}{\operatorname{FP}}
\newcommand{\av}{\mathcal R}
\newcommand{\tr}{\operatorname{Tr}}

\newcommand{\bK}{\overline{B_K}}
\newcommand{\HHH}{\mathcal H}
\title[Robin rigidity on Kor\'anyi balls]{Rigidity for nonlinear Robin problems on\\ Kor\'anyi balls in the Heisenberg group}
\author{Shenghui Sun}
\author{Yuzhou Zhang}
\address{School of Mathematical Sciences, Harbin Normal University,\newline
\hspace*{\parindent}Harbin 150025, Heilongjiang Province, China}
\email[Shenghui Sun]{2025400051@stu.hrbnu.edu.cn}
\email[Yuzhou Zhang]{yuzhouzhang@stu.hrbnu.edu.cn}
\date{}
\begin{document}
\begin{abstract}
We study positive weak solutions of \(\DeltaH u=0\) in a Kor\'anyi ball with the nonlinear boundary condition \(N_Hu+\lambda u=u^q\), where \(N_H\) denotes the outward horizontal normal derivative. For every \(q>1\) and \(\lambda>0\), we prove that \(u\equiv\lambda^{1/(q-1)}\) if \(u\) and its horizontal derivatives through a sufficiently high finite order extend continuously up to the boundary near one characteristic point. The same conclusion holds if the boundary trace has sufficiently high order of contact with \(\lambda^{1/(q-1)}\) at one such point. No symmetry of the solution is assumed.
\end{abstract}
\maketitle

\section{Introduction}

Let \(B^d\) be the Euclidean unit ball, \(d\ge3\), and let \(\nu\) be the outward unit normal to its boundary. For \(q>1\) and \(\lambda>0\), consider the problem
\[
 \begin{cases}
  \Delta u=0 & \text{in } B^d,\\
  \partial_\nu u+\lambda u=u^q & \text{on } \partial B^d,
 \end{cases}
 \qquad u>0.
\]
At \(q=d/(d-2)\) and \(\lambda=(d-2)/2\), this is the boundary Yamabe problem on the ball. Indeed, let \(g_0\) be the Euclidean metric and set \(\widetilde g=u^{4/(d-2)}g_0\). The scalar curvature of \(\widetilde g\) vanishes precisely when \(u\) is harmonic. With mean curvature normalized to be one on the Euclidean unit sphere, the boundary curvature transforms according to
\[
 \partial_\nu u+\frac{d-2}{2}u
 =\frac{d-2}{2}H_{\widetilde g}\,u^{d/(d-2)}.
\]
For constant positive \(H_{\widetilde g}\), a rescaling of \(u\) gives the critical problem above. Its positive solutions form the conformal family associated with the sharp Sobolev trace inequality of Escobar \cite{EscobarConstant,EscobarClass,EscobarBoundary}.

Beckner's trace inequalities \cite{Beckner} give a family of subcritical problems with \(\lambda=1/(q-1)\). Guo and Wang \cite{GuoWang} conjectured rigidity on the ball throughout the range \(1<q<d/(d-2)\), \(0<\lambda\le 1/(q-1)\). Wang \cite{Wang} formulated the corresponding problem on compact Riemannian manifolds with nonnegative Ricci curvature and boundary principal curvatures at least one. Following the results in \cite{GHW,LinOu,Ou}, Gu and Li \cite[Theorem~1.1]{GuLi} proved that every smooth positive solution on the closed ball is constant for
\[
 1<q\le\frac{d}{d-2},\qquad 0<\lambda\le\frac{1}{q-1},
\]
except when equality holds in both upper bounds.

\subsection{The horizontal Robin problem}
On the Heisenberg group \(\HH=\mathbb C^n\times\RR\), let \(\theta\) be the standard contact form and \(Q=2n+2\) the homogeneous dimension. The Webster scalar curvature of \(\theta\) vanishes. Under the conformal change \(\widehat\theta=u^{2/n}\theta\), the vanishing of the Webster scalar curvature of \(\widehat\theta\) is equivalent to \(\DeltaH u=0\) by the CR Yamabe equation \cite{JerisonLee}.

Let \(\nu_H\) be the outward horizontal unit normal along the noncharacteristic part of a smooth boundary. Write \(N_Hu=\nu_H(u)\) and use the unnormalized horizontal mean curvature \mbox{\(\HHH=\operatorname{div}_{dV}\nu_H\)}, where \(dV\) is Haar volume. Under the change of contact form, \(\widehat\nu_H=u^{-1/n}\nu_H\) and \(d\widehat V=u^{Q/n}dV\). Hence
\[
 \widehat{\HHH}
 =u^{-Q/n}\operatorname{div}_{dV}\!\left(u^{(Q-1)/n}\nu_H\right),
 \qquad
 N_Hu+\frac{n}{Q-1}\HHH u
 =\frac{n}{Q-1}\widehat{\HHH}\,u^{1+1/n}.
\]
On the Kor\'anyi unit ball
\[
 B_K=\{(z,t)\in\mathbb C^n\times\RR: |z|^4+t^2<1\},
\]
the only characteristic points are \(P_\pm=(0,\pm1)\). Away from these points, \(\HHH=(Q-1)|z|\). Our curvature \(\HHH\) is \(2n-1\) times the normalized horizontal mean curvature used in \cite{GMT}. For constant positive \(\widehat{\HHH}\), the boundary equation thus reduces, after rescaling \(u\), to
\[
 N_Hu+n|z|u=u^{1+1/n}.
\]

We consider the family obtained by replacing \(n|z|\) with a constant \(\lambda>0\) and \(1+1/n\) with an arbitrary exponent \(q>1\). Let \(d\sigma_H\) denote horizontal perimeter measure. The functional
\[
 \mathcal E_{\lambda,q}(u)=
 \frac12\int_{B_K}|\nabla_Hu|^2\dd V
 +\frac{\lambda}{2}\int_{\partial B_K}u^2\dd\sigma_H
 -\frac1{q+1}\int_{\partial B_K}|u|^{q+1}\dd\sigma_H
\]
is defined on the horizontal energy space with trace in \(L^{q+1}(\partial B_K,d\sigma_H)\). Its Euler--Lagrange equation for positive functions is
\begin{equation}\label{prob}
 \begin{cases}
 \DeltaH u=0 &\text{in } B_K,\\
 N_Hu+\lambda u=u^q &\text{on } \partial B_K\setminus\{P_+,P_-\}.
 \end{cases}
\end{equation}
Under the Heisenberg dilations, the Dirichlet energy and the perimeter scale with degrees \(Q-2\) and \(Q-1\). The scaling relation \((Q-2)(q+1)=2(Q-1)\) gives the critical power \(q=Q/(Q-2)=1+1/n\) of the curvature equation.

\subsection{Main results}
Let \(W_H^{1,2}(B_K)\) denote the space of \(L^2\) functions with first horizontal derivatives in \(L^2\). A positive weak solution of \eqref{prob} is a real \(u\in W_H^{1,2}(B_K)\), positive in \(B_K\), whose nonnegative trace \(f\) satisfies \(f^q\in L^1(\partial B_K,d\sigma_H)\) and
\begin{equation}\label{weakH}
 \int_{B_K}\langle\nabla_Hu,\nabla_H\varphi\rangle\dd V
 =\int_{\partial B_K}(f^q-\lambda f)\varphi\dd\sigma_H
 \qquad\text{for all real }\varphi\in C^\infty(\bK).
\end{equation}
The trace is taken locally along transverse horizontal flows off the two poles, which have zero perimeter measure. For a relatively open set \(E\subset\bK\), \(C_H^m(E)\) consists of continuous functions on \(E\) whose ordered horizontal derivatives of lengths \(1,\dots,m\), taken distributionally in the interior, extend continuously to \(E\).

Set \(c=\lambda^{1/(q-1)}\) and \(L=(q-1)\lambda\). Then \(c\) is the positive constant solution of \eqref{prob}, and the linearized boundary condition at \(c\) is \(N_Hv=Lv\).

\begin{theorem}\label{main}
Let \(n\ge1\), \(q>1\) and \(\lambda>0\). There exists a positive integer \(M=M(n,L)\) such that every positive weak solution of \eqref{prob} belonging to \(C_H^M\) in a relative neighborhood of one of the characteristic points \(P_\pm\) is identically \(c\).
\end{theorem}

\begin{corollary}\label{smooth}
A positive weak solution of \eqref{prob} that is \(C_H^\infty\) or \(C^\infty\) near one characteristic point is constant.
\end{corollary}

The same conclusion holds if, for some \(\sigma\in\{-1,1\}\), the trace satisfies
\[
 \bigl|f(z,\sigma\sqrt{1-|z|^4})-c\bigr|\le C|z|^M
\]
for \(d\sigma_H\)-almost every point on a cap about \(P_\sigma\) (Corollary~\ref{contactcriterion}). The integer \(M\) is independent of the solution, the constant \(C\) and the size of the cap.

\subsection{The harmonic lift and the proof of rigidity}
For \(F(z,t)=|z|^4+t^2-1\), the boundary identity
\[
 \langle\nabla_H F,\nabla_Hu\rangle=4|z|(u^q-\lambda u)
\]
holds on each noncharacteristic cap where \(u\) is \(C_H^1\). A comparison argument for the angular mean gives positivity at the pole. If the first nonzero term in the boundary expansion of \(u^q-\lambda u\) has degree \(j<m\), its product with \(|z|\) is homogeneous of degree \(j+1\) but has parity \((-1)^j\) under \(z\mapsto-z\). This is incompatible with the polynomial expansion of the left-hand side through degree \(j+1\). Consequently, \(C_H^m\) regularity at the pole implies \(u-c=O(|z|^m)\) on the boundary.

Averaging \(u\) in the directions of \(z\) and setting \(s=|z|^2=|\xi|\) gives a harmonic function \(U(\xi,t)\) on
\[
 B=\{(\xi,t)\in\RR^{n+1}\times\RR:|\xi|^2+t^2<1\}.
\]
Write \(\widehat P_\pm=(0,\pm1)\) for the poles of \(B\) and \(\omega_0=(2\sqrt{s})^{-1}\) on the punctured sphere. We call a function axisymmetric if it is invariant under rotations of \(\xi\). By strict convexity of \(v\mapsto v^q\), the deviation \(H=U-c\), with trace \(h\), satisfies \(\partial_\nu H=L\omega_0 h+\mu\) for a nonnegative measure \(\mu\). In weak form this equation reads
\begin{equation}\label{weakB}
 \int_B H\Delta\psi\dd x
 =\int_{\partial B}h\,\partial_\nu\psi\dd\sigma
 -L\int_{\partial B}\omega_0 h\psi\dd\sigma
 -\int_{\partial B}\psi\dd\mu
\end{equation}
for every \(\psi\in C^\infty(\overline B)\), including tests supported near either pole. Here \(d\sigma\) denotes Euclidean surface measure.

\begin{theorem}\label{lifted-main}
For every \(n\ge1\) and \(L>0\) there exists a positive integer \(p_*=p_*(n,L)\) with the following property. Let \(H\) be the Poisson extension of a real axisymmetric \(h\in L^1(\partial B,\omega_0\dd\sigma)\) satisfying \eqref{weakB} for a finite nonnegative Radon measure \(\mu\) on \(\partial B\). If \(H\) extends continuously to a relative neighborhood of one pole \(\widehat P\) and
\begin{equation}\label{vanish}
 |H(x)|\le C|x-\widehat P|^{p_*}
\end{equation}
there, then \(H=0\) and \(\mu=0\).
\end{theorem}

For each integer \(p\ge1\), put
\begin{equation}\label{morder}
 m(p)=
 \begin{cases}
 2p-1,&p\ \text{odd},\\
 2,&p=2,\\
 2p-3,&p\ge4\ \text{even}.
 \end{cases}
\end{equation}
Proposition~\ref{upgrade} converts contact of order \(m(p)\) in \(z\) into decay of order \(p\) for \(H\). Thus one may take \(M=m(p_*)\) in Theorem~\ref{main}. The argument yields no explicit bound for \(p_*\).

The sign condition in \eqref{weakB} is on the Robin residual \(\mu=\partial_\nu H-L\omega_0h\), not on the full normal flux. Baouendi and Rothschild \cite{BR} impose a sign condition on a weighted trace. The local sign of the residual permits arbitrarily high orders of vanishing, as shown by \eqref{localexample}. The global equation supplies the compactness needed for a uniform bound.

To prove Theorem~\ref{lifted-main}, we normalize a sequence of nonzero solutions with increasing orders of vanishing. A Kelvin transformation takes the ball to a half-space and the chosen pole to the origin. In terms of the radial variable \(S\) on the boundary plane, the Robin coefficient becomes \(S^{-1}b(\sqrt S)\), with \(b\) analytic and \(b(0)=0\). For each integer \(k\ge0\), we construct a singular harmonic function whose trace is comparable to \(S^{-n-2k}\) on a disk independent of \(k\). Estimates for the Robin residuals of these functions give uniform bounds on the inverse moments of the transformed measures. These bounds force the limiting measure to vanish near the pole. Although the constants in the decay estimates may diverge, the singular integral identities pass to the limit and exclude every possible leading term in the local expansion of Fall and Felli \cite{FallFelli}. Finally, \(\mu=0\) implies \(f=c\) almost everywhere by strict convexity, which recovers the original solution without a symmetry assumption.

\section{Preliminaries}\label{sec:prelim}

\subsection{The Heisenberg group and the horizontal frame}
Write \(z^\alpha=x^\alpha+iy^\alpha\), \(1\le\alpha\le n\), and sum over repeated Greek indices in contractions. The group law, dilations and homogeneous norm on \(\HH\) are
\[
 (z,t)\circ(w,v)=(z+w,t+v+2\operatorname{Im}(z^\alpha\bar w^\alpha)),
 \qquad \delta_a(z,t)=(az,a^2t),\qquad
 \rho_K=(|z|^4+t^2)^{1/4}.
\]
Haar measure is \(dV=dz\,dt\). The horizontal bundle is the kernel of
\(\theta=dt+2\sum_\alpha(x^\alpha\,dy^\alpha-y^\alpha\,dx^\alpha)\).
With the complex frame convention of \cite{MaOu}, put
\begin{equation}\label{fields}
 Z_\alpha=\partial_{z^\alpha}+i\bar z^\alpha\partial_t,\quad
 Z_{\bar\alpha}=\overline{Z_\alpha},\quad T=\partial_t,\quad
 v_\alpha=Z_\alpha v,\quad
 v_{\alpha\bar\beta}=Z_{\bar\beta}Z_\alpha v .
\end{equation}
Here \(2\partial_{z^\alpha}=\partial_{x^\alpha}-i\partial_{y^\alpha}\) and \(v_{\bar\alpha}=Z_{\bar\alpha}v\). We take
\[
 X_\alpha=Z_\alpha+Z_{\bar\alpha}=\partial_{x^\alpha}+2y^\alpha T,\qquad
 Y_\alpha=i(Z_\alpha-Z_{\bar\alpha})=\partial_{y^\alpha}-2x^\alpha T
\]
as an orthonormal horizontal frame. These left-invariant fields satisfy
\([X_\alpha,Y_\beta]=-4\delta_{\alpha\beta}T\), and all other brackets between distinct frame fields vanish. For real \(v,\varphi\),
\[
 \begin{aligned}
 \nabla_Hv&=\sum_\alpha[(X_\alpha v)X_\alpha+(Y_\alpha v)Y_\alpha],\\
 \langle\nabla_Hv,\nabla_H\varphi\rangle
 &=4\operatorname{Re}(v_\alpha\varphi_{\bar\alpha}),\qquad
 |\partial v|^2=v_\alpha v_{\bar\alpha},\\
 \DeltaH v&=v_{\alpha\bar\alpha}+v_{\bar\alpha\alpha}
 =\tfrac12\sum_\alpha(X_\alpha^2+Y_\alpha^2)v .
 \end{aligned}
\]
Set \(r=|z|\), \(s=r^2\) and \(A=\sum_\alpha(y^\alpha\partial_{x^\alpha}-x^\alpha\partial_{y^\alpha})\). Expanding the squares gives
\begin{equation}\label{lapcoord}
 \DeltaH=\tfrac12\Delta_z+2r^2\partial_{tt}+2A\partial_t .
\end{equation}
The function \(\rho_K^{2-Q}\) is, up to a factor, the fundamental solution of the sub-Laplacian \cite{Folland}. In particular, distributional solutions of \(\DeltaH u=0\) are smooth in the interior \cite{Folland,FS}.

\subsection{The horizontal normal and perimeter measure}
For \(F=r^4+t^2-1\) one has
\[
 F_\alpha=2(s+it)\bar z^\alpha,\qquad
 F_{\bar\alpha}=2(s-it)z^\alpha,\qquad
 |\partial F|^2=4s\rho_K^4.
\]
A boundary point is characteristic if its tangent space contains the horizontal space, equivalently if \(\nabla_HF=0\). This occurs precisely at \(P_\pm\). Elsewhere, \(\nu_H=\nabla_HF/|\nabla_HF|\). Since \(|\nabla_HF|=2|\partial F|\), the corresponding normal derivative is
\begin{equation}\label{normal}
 N_H=\frac{F_{\bar\alpha}Z_\alpha+F_\alpha Z_{\bar\alpha}}{|\partial F|},
 \qquad N_Hv=\frac{2\operatorname{Re}(F_{\bar\alpha}v_\alpha)}{|\partial F|}.
\end{equation}
On \(\partial B_K\) we have \(|\partial F|=2r\). Hence, for \(r>0\),
\begin{equation}\label{normalpolar}
 \begin{aligned}
 N_H&=\frac1r\sum_\alpha
 \big[(s x^\alpha+t y^\alpha)X_\alpha+(s y^\alpha-t x^\alpha)Y_\alpha\big]\\
 &=r^2\partial_r+\frac tr A+2rt\partial_t .
 \end{aligned}
\end{equation}
Here \(\partial_r\) acts at fixed \(t\) before restriction to the sphere. Denote by \(\mathcal N\) the field given by the first line of \eqref{normalpolar} for all \(r>0\). Direct differentiation gives
\[
 |\mathcal N|^2=\rho_K^4,\qquad \operatorname{div}_{dV}\mathcal N=(2n+3)r,\qquad \mathcal N\rho_K=r\rho_K .
\]
The horizontal unit normal to the level sets of \(\rho_K\) is \(\rho_K^{-2}\mathcal N\). Its divergence is \((2n+1)r/\rho_K^2\), which gives the curvature formula in the introduction.

Let \(dS_E\) and \(\nu_E\) denote Euclidean surface measure and the Euclidean outward unit normal. The horizontal perimeter measure \cite{DGN} is
\[
 d\sigma_H=\frac{|\nabla_HF|}{|\nabla_EF|}\,dS_E
 =\frac{2r}{\sqrt{4r^6+t^2}}\,dS_E .
\]
Since each horizontal field is divergence free with respect to \(dV\),
\[
 \begin{aligned}
 \operatorname{div}_E(\varphi\nabla_H v)
 &=\langle\nabla_Hv,\nabla_H\varphi\rangle+2\varphi\DeltaH v,\\
 (\varphi\nabla_H v)\cdot\nu_E\,dS_E&=\varphi N_Hv\,d\sigma_H .
 \end{aligned}
\]
Thus for smooth real functions \(v,\varphi\),
\begin{equation}\label{green}
 \int_{B_K}\langle\nabla_Hv,\nabla_H\varphi\rangle\dd V
 =-2\int_{B_K}\varphi\DeltaH v\dd V
   +\int_{\partial B_K}\varphi N_Hv\dd\sigma_H .
\end{equation}

\subsection{Horizontal regularity and boundary values}
Continuity on \(\bK\) refers to its relative Euclidean topology, equivalently the topology induced by the homogeneous distance. The derivatives in \(C_H^m\) are ordered products of the fields \(X_\alpha,Y_\alpha\). Ordinary boundary derivatives are understood in the one-sided sense.

\begin{lemma}\label{commutator-regularity}
On every relatively open subset of \(\bK\) and for each integer \(m\ge1\),
\[
 C_H^{2m}\subseteq C^m\subseteq C_H^m .
\]
In particular, \(C_H^\infty=C^\infty\).
\end{lemma}
\begin{proof}
For an ordered product \(D_H^I\) of the fields \(X_\alpha,Y_\alpha\), the identities
\[
 \partial_t=-\tfrac14[X_1,Y_1],\qquad
 \partial_{x^\alpha}=X_\alpha-2y^\alpha\partial_t,\qquad
 \partial_{y^\alpha}=Y_\alpha+2x^\alpha\partial_t
\]
and the product rule give
\[
 \partial^\beta v=\sum_{|I|\le 2|\beta|}a_{\beta I}D_H^I v,\qquad
 D_H^I v=\sum_{|\beta|\le |I|}b_{I\beta}\partial^\beta v
\]
with smooth coefficients. The identities hold distributionally in the interior. Continuity up to the boundary gives the two inclusions in local boundary charts.
\end{proof}

On a compact noncharacteristic patch, let \(\mathcal F_\tau\) be the flow of
\(\nabla_HF/|\nabla_HF|^2\). For \(x\) in the patch and small \(\tau\le0\),
\[
 F(\mathcal F_\tau x)=\tau,\qquad
 \partial_\tau (u\circ\mathcal F_\tau)
 =\left(\frac{\langle\nabla_H u,\nabla_H F\rangle}{|\nabla_H F|^2}\right)\circ\mathcal F_\tau .
\]
For \(u\in W_H^{1,2}(B_K)\) both \(u\circ\mathcal F_\tau\) and its \(\tau\)-derivative are square integrable in these coordinates. The one-dimensional trace theorem gives \(u\circ\mathcal F_\tau\to f\) in local \(L^2\) on the patch as \(\tau\uparrow0\). For continuous \(u\), \(f\) is the boundary restriction.

\subsection{Unitary averaging and harmonic lifting}
The unitary group \(U(n)=\{R\in\mathbb C^{n\times n}:R^*R=I\}\) acts by \((z,t)\mapsto(Rz,t)\). These maps preserve the group law, horizontal metric, Haar volume and perimeter. Let \(dR\) be Haar probability measure on \(U(n)\), and let \(d\zeta\) be normalized surface measure on \(\mathbb S^{2n-1}\). For every unit vector \(e\in\mathbb C^n\), the image of \(dR\) under \(R\mapsto Re\) is \(d\zeta\) by transitivity and invariance. Thus
\[
 \bar u(z,t)=\int_{U(n)}u(Rz,t)\dd R=w(|z|^2,t),\qquad
 w(s,t)=\int_{\mathbb S^{2n-1}}u(\sqrt s\,\zeta,t)\dd\zeta .
\]
The average commutes with \(\DeltaH\) and satisfies
\(\|\nabla_H\bar u\|_2\le\|\nabla_Hu\|_2\) by Jensen's inequality. Define
\[
 U(\xi,t)=w(|\xi|,t),\qquad
 (\av f)(\xi,t)=\int_{\mathbb S^{2n-1}} f(\sqrt{|\xi|}\,\zeta,t)\dd\zeta
\]
in \(B\) and at \(d\sigma\)-almost every nonpolar point of \(\partial B\), respectively.

\begin{lemma}\label{harmonic-lift}
If \(\DeltaH u=0\) distributionally in \(B_K\), then \(U\) is harmonic in \(B\). Continuity of \(u\) up to a cap about a pole implies continuity of \(U\) up to the corresponding lifted cap.
\end{lemma}
\begin{proof}
For \(s=r^2>0\), substituting \(\partial_r=2r\partial_s\) in \eqref{lapcoord} yields
\[
 \DeltaH=2s\left(\partial_{ss}+\frac ns\partial_s+\partial_{tt}\right)
          +\frac1{2s}\Delta_{\mathbb S^{2n-1}}+2A\partial_t .
\]
Both angular terms integrate to zero since
\[
 \int_{\mathbb S^{2n-1}}\Delta_{\mathbb S^{2n-1}} u\dd\zeta
 =\int_{\mathbb S^{2n-1}} A u_t\dd\zeta=0
\]
by the divergence theorem and rotation invariance. Thus, for \(|\xi|=s>0\),
\[
 \Delta U=w_{ss}+\frac ns w_s+w_{tt}=0.
\]
For \(\zeta=a+ib\) put \(D_\zeta=\sum_\alpha(a_\alpha X_\alpha+b_\alpha Y_\alpha)\).
On \(z=\ell\zeta\) its central coefficient is zero. Since
\(\int_{\mathbb S^{2n-1}}D_\zeta u(0,t)\dd\zeta=0\),
\[
 w_s(s,t)=\frac12\int_{\mathbb S^{2n-1}}\int_0^1
 D_\zeta^2u(\tau\sqrt{s}\,\zeta,t)\dd\tau\dd\zeta .
\]
Thus \(w_s,w_t\) are locally bounded up to \(s=0\). For \(\psi\in C_c^\infty(B)\), Green's formula gives
\[
 \left|\int_{B\cap\{|\xi|>\epsilon\}}U\Delta\psi\dd x\right|
 \le\int_{B\cap\{|\xi|=\epsilon\}}
  \bigl(|U|\,|\partial_s\psi|+|\psi|\,|w_s|\bigr)\dd S
 \le C_\psi\epsilon^n .
\]
Letting \(\epsilon\downarrow0\) gives \(\int_B U\Delta\psi\dd x=0\). Weyl's lemma gives harmonicity. The averaging formula gives continuity up to the cap.
\end{proof}

\begin{proposition}\label{averaged}
Let \(u\) be a positive weak solution as in \eqref{weakH}. Then \(U\in H^1(B)\) is positive in \(B\) with trace \(h_0=\av f\), the angular mean of the original trace. With \(J=\av(f^q)\), its weak flux is
\begin{equation}\label{Uflux}
 \partial_\nu U=\omega_0(J-\lambda h_0).
\end{equation}
In particular \(H=U-c\) satisfies \eqref{weakB}, with \(h=h_0-c\) and
\begin{equation}\label{source}
 \dd\mu=\omega_0\Phi_f\dd\sigma,\qquad
 \Phi_f=\av[\Phi(f)],\qquad
 \Phi(v)=v^q-c^q-qc^{q-1}(v-c)\quad(v\ge0).
\end{equation}
Here \(\Phi_f\ge0\), and \(\Phi(v)=0\) if and only if \(v=c\).
\end{proposition}
\begin{proof}
Set \(C_n=2|\mathbb S^{2n-1}|/|\mathbb S^n|\). In the variables \(s=|z|^2=|\xi|\) and \(t\), integration over the angular variables gives the volume densities
\[
 \tfrac12|\mathbb S^{2n-1}|s^{n-1}\dd s\dd t
 \quad\text{and}\quad
 |\mathbb S^n|s^n\dd s\dd t
\]
on \(B_K\) and \(B\), respectively. Since
\((\bar u)_\alpha=\bar z^\alpha(w_s+iw_t)\), Lemma~\ref{harmonic-lift} yields
\[
 \begin{aligned}
 \int_B U^2\dd x
 &=\frac4{C_n}\int_{B_K}s\bar u^2\dd V
 \le\frac4{C_n}\int_{B_K}u^2\dd V,\\
 \int_{B_K}|\nabla_H\bar u|^2\dd V
 &=4\int_{B_K}s(w_s^2+w_t^2)\dd V
 =C_n\int_B|\nabla U|^2\dd x .
 \end{aligned}
\]
Hence \(U\in H^1(B)\). On \(t=\pm\sqrt{1-s^2}\), the corresponding surface densities satisfy
\[
 |\mathbb S^{2n-1}|s^{n-1/2}\frac{\dd s}{|t|}
 =C_n\omega_0|\mathbb S^n|s^n\frac{\dd s}{|t|}.
\]
The equator is null for both measures. Thus, for \(g\in L^1(d\sigma_H)\),
\[
 \int_{\partial B_K}g\dd\sigma_H
 =C_n\int_{\partial B}\omega_0\av g\dd\sigma .
\]

The flow \(\mathcal F_\tau\) commutes with the unitary action. On each closed band separated from the poles,
\[
 \bar u\circ\mathcal F_\tau=\overline{u\circ\mathcal F_\tau}
 \longrightarrow(\av f)(|z|^2 e,t)
 \quad\text{in }L^2\quad(\tau\uparrow0),
\]
where \(e\in\mathbb S^n\) is fixed. In the coordinates \((s,t)\),
\[
 \big(\langle\nabla_HF,\nabla_Hs\rangle,\langle\nabla_HF,\nabla_Ht\rangle\big)
 =8s(s,t).
\]
The projected flow is transverse to the lifted sphere. On the band the weighted energy in \((s,t)\) is equivalent to the ordinary \(H^1\) energy, so uniqueness of the Sobolev trace gives \(\tr U=\av f\) there. Exhaustion gives the identity almost everywhere.

For axisymmetric \(\psi\in C^\infty(\overline B)\) take
\(\varphi(z,t)=\psi(|z|^2 e,t)\) with the same \(e\). By unitary invariance and \eqref{weakH},
\[
 \begin{aligned}
 C_n\int_B\nabla U\cdot\nabla\psi\dd x
 &=\int_{B_K}\langle\nabla_H\bar u,\nabla_H\varphi\rangle\dd V\\
 &=\int_{B_K}\langle\nabla_H u,\nabla_H\varphi\rangle\dd V\\
 &=C_n\int_{\partial B}\omega_0(J-\lambda h_0)\psi\dd\sigma .
 \end{aligned}
\]
Averaging in \(\xi\) extends the identity to arbitrary smooth tests. The surface formula gives \(J,h_0\in L^1(\omega_0\dd\sigma)\). Since
\[
 J-\lambda h_0=L(h_0-c)+\Phi_f,\qquad
 \Phi(c)=0,\quad \Phi(v)>0\quad(v\ge0,\ v\ne c)
\]
by strict convexity, integration by parts on \(\psi\) gives \eqref{weakB}. Uniqueness of the \(H^1\) Dirichlet problem identifies \(U\) with the Poisson extension of \(h_0\).
\end{proof}

\subsection{Two consequences of Green's formula}
\begin{lemma}\label{patch}
Let \(u\) satisfy \eqref{weakH} and be \(C_H^1\) in a relative neighborhood of a boundary patch. Then \(N_Hu=f^q-\lambda f\) pointwise on the noncharacteristic part of the patch.
\end{lemma}
\begin{proof}
Take a smooth test \(\varphi\) supported in the patch and its inner collar. Under \(\delta_a\) the components of the unit normal in the horizontal frame are unchanged and the perimeter measure scales by \(a^{Q-1}\). By \eqref{green} and interior harmonicity,
\[
 \begin{aligned}
 \int_{\{\rho_K<a\}}\langle\nabla_Hu,\nabla_H\varphi\rangle\dd V
 &=a^{Q-1}\int_{\partial B_K}(\varphi\circ\delta_a)
       \langle(\nabla_Hu)\circ\delta_a,\nu_H\rangle\dd\sigma_H\\
 &\longrightarrow\int_{\partial B_K}\varphi N_Hu\dd\sigma_H,\qquad a\uparrow1.
 \end{aligned}
\]
Here the gradient is identified with its horizontal components. The limit follows from continuity on the support and the null perimeter of the poles. By \eqref{weakH},
\[
 \int_{\partial B_K}(N_Hu-f^q+\lambda f)\varphi\dd\sigma_H=0.
\]
Continuity and positivity of the surface density off the poles give the assertion.
\end{proof}

\begin{lemma}\label{dilation}
If \(v\in W_H^{1,2}(B_K)\) is harmonic in \(B_K\), then \(v\circ\delta_a\to v\) in \(W_H^{1,2}(B_K)\) as \(a\uparrow1\). In particular, if
\(\int_{B_K}\langle\nabla_Hv,\nabla_H\varphi\rangle\dd V=0\)
for all \(\varphi\in C^\infty(\bK)\), then \(v\) is constant.
\end{lemma}
\begin{proof}
For \(g\in L^2(B_K)\), approximation by continuous functions and
\[
 \|g\circ\delta_a\|_2^2=a^{-Q}\int_{\{\rho_K<a\}}|g|^2\dd V
 \le a^{-Q}\|g\|_2^2
\]
give \(g\circ\delta_a\to g\) in \(L^2\). Hence
\[
 v\circ\delta_a\to v,\qquad
 \nabla_H(v\circ\delta_a)=a(\nabla_H v)\circ\delta_a\to\nabla_H v
 \quad\text{in }L^2.
\]
By interior smoothness \(v\circ\delta_a\) is an admissible test for \(a<1\). If the flux vanishes,
\[
 0=\lim_{a\uparrow1}\int_{B_K}
 \langle\nabla_Hv,\nabla_H(v\circ\delta_a)\rangle\dd V
 =\|\nabla_Hv\|_2^2 .
\]
Thus \(Tv=-[X_1,Y_1]v/4=0\), and all coordinate derivatives vanish.
\end{proof}

For a Kor\'anyi ball of radius \(a>0\) centered at \(x_0\), the rescaling
\[
 \widehat u(x)=a^{1/(q-1)}u(x_0\circ\delta_a x)
\]
takes the weak problem to \eqref{weakH} with parameter \(a\lambda\). Indeed, horizontal derivatives, volume and perimeter scale by \(a,a^Q,a^{Q-1}\), respectively. Thus horizontal regularity of order \(M(n,aL)\) near one pole suffices for rigidity on this ball.

\subsection{A local representation for weak Robin data}\label{sec:halfspace}
In the upper half-space write \(x=\nobreak(\Xi,T)\in\RR^{n+1}\times(0,\infty)\), \(S=|\Xi|\) and \(\rho=|x|\). Set \(B_R^+=\{\rho<R,\ T>0\}\), \mbox{\(B'_R=\{S<R,\ T=0\}\)}. Integration on these sets is with respect to \(dx\) and \(d\Xi\), respectively.

\begin{lemma}\label{layer}
Let \(V\) be harmonic in \(B_R^+\) and locally integrable up to \(B'_R\). Suppose \(v,g\in L^1_{\mathrm{loc}}(B'_R)\) satisfy
\[
 \int_{B_R^+}V\Delta\phi=\int_{B'_R}(-v\phi_T-g\phi)
\]
for every smooth test supported away from the curved face. Let \(\chi\in C_c^\infty(B'_R)\) be radial and equal to one near zero. Then, near zero, the even extension \(W(\Xi,T)=V(\Xi,|T|)\) admits the decomposition
\[
 W=A+P,\qquad P(x)=-2\int\Gamma(x-(y,0))\chi(y)g(y)\dd y,\qquad
 \Gamma(x)=-\frac{|x|^{-n}}{n|\mathbb S^{n+1}|},
\]
where \(A\) is harmonic and even in \(T\). The slices \(V(\cdot,T)\) converge to \(v\) in local \(L^1\) as \(T\downarrow0\), and \(v=A(\cdot,0)+P(\cdot,0)\) almost everywhere near zero. If \(g\) is bounded there, \(V\) extends continuously to the plane near zero.
\end{lemma}
\begin{proof}
For \(\phi\in C_c^\infty(B_R)\), the weak identity applied to
\(\phi(\Xi,T)+\phi(\Xi,-T)\) gives
\[
 \langle\Delta W,\phi\rangle=-2\int_{B_R'}g(\Xi)\phi(\Xi,0)\dd\Xi,
 \qquad \Delta P=-2\chi g\,\delta_{\{T=0\}} .
\]
Thus \(A=W-P\) is even and harmonic near zero by Weyl's lemma. Since
\((|\Xi-y|^2+T^2)^{-n/2}\le|\Xi-y|^{-n}\in L^1_{\rm loc}(\RR^{n+1})\),
Fubini and dominated convergence give \(P(\cdot,T)\to P(\cdot,0)\) in local \(L^1\). Moreover,
\[
 -P_T(\Xi,T)=\frac{2}{|\mathbb S^{n+1}|}
 \int\frac{T\chi(y)g(y)}{(|\Xi-y|^2+T^2)^{(n+2)/2}}\dd y
\]
is the Poisson regularization of \(\chi g\), hence converges to \(\chi g\) in local \(L^1\). Green's formula on \(T>\epsilon\), followed by \(\epsilon\downarrow0\), gives for tests supported sufficiently close to zero
\[
 \int_{B_R^+}V\Delta\phi
 =-\int_{B_R'}\big[(A(\cdot,0)+P(\cdot,0))\phi_T+g\phi\big]\dd\Xi,
\]
since \(A_T(\cdot,0)=0\). Taking \(\phi(\cdot,0)=0\) with arbitrary \(\phi_T(\cdot,0)\) identifies \(v\). If \(g\) is bounded near zero, then uniformly in \(T\),
\[
 \int_{|\Xi-y|<\epsilon}
 \frac{|\chi(y)g(y)|}{(|\Xi-y|^2+T^2)^{n/2}}\dd y
 \le C\int_0^\epsilon r^{-n}r^n\dd r=C\epsilon
\]
for \(\Xi\) near zero. Dominated convergence on the complement gives continuity.
\end{proof}

\section{Boundary regularity and decay estimates}\label{sec:decay}

\subsection{Boundary expansions at characteristic points}
We expand the boundary trace directly in horizontal derivatives. This avoids the loss of differentiability in Lemma~\ref{commutator-regularity}.

\begin{lemma}\label{boundary-taylor}
Fix \(P_\sigma=(0,\sigma)\), \(\sigma=\pm1\), and put \(\tau(z)=\sigma\sqrt{1-|z|^4}\). If \(F_0\) is locally \(C_H^m\) at \(P_\sigma\), \(m\ge0\) an integer, then \(F_0(z,\tau(z))\) has an ordinary polynomial expansion through degree \(m\) in the real coordinates of \(z\), with remainder \(o(|z|^m)\) uniform in the direction of \(z\).
\end{lemma}

\begin{proof}
Write \(z=r\zeta\), \(|\zeta|=1\), and \(\tau=\tau(r\zeta)\). The segment
\((h\zeta,\tau)\), \(0\le h\le r\), is an integral curve of \(D_\zeta\), interior except at its endpoint. In flow coordinates the fundamental theorem of calculus holds on almost every line and hence, by continuity, on every line. For \(m\ge1\), Taylor's formula along the segment gives
\[
 \left|F_0(r\zeta,\tau)-\sum_{j=0}^m
 \frac{r^j}{j!}D_\zeta^jF_0(0,\tau)\right|
 \le\frac{r^m}{m!}
 \sup_{0\le h\le r}|D_\zeta^m F_0(h\zeta,\tau)-D_\zeta^m F_0(0,\tau)|
 =o(r^m).
\]
The estimate is uniform in \(\zeta\) by uniform continuity of the finitely many horizontal derivatives of length \(m\). The case \(m=0\) follows by continuity.

For \(0\le j\le m\), let \(\ell=m-j\). Since \(T=-[X_1,Y_1]/4\), the derivatives \(T^kD_\zeta^jF_0\) extend continuously to \(P_\sigma\) for \(2k\le\ell\). If \(\ell\ge2\), then
\[
 |\tau-\sigma|=\frac{r^4}{1+\sqrt{1-r^4}},\qquad
 4\lfloor\ell/2\rfloor\ge\ell,
\]
and Taylor expansion in \(t\) yields
\[
 D_\zeta^j F_0(0,\tau)
 =\sum_{2k\le\ell}\frac{(\tau-\sigma)^k}{k!}
 T^kD_\zeta^jF_0(P_\sigma)+o(r^\ell).
\]
For \(\ell=0\) this follows by continuity.

For \(\ell=1\), put \(a=\sqrt{\delta/8}\). Writing \(e^{hX}\) for the time-\(h\) flow of \(X\), we have
\[
 e^{\sigma aY_1}e^{-aX_1}e^{-\sigma aY_1}e^{aX_1}
 (0,\sigma(1-\delta))=(0,\sigma(1-\delta/2)).
\]
Along the four segments,
\[
 |z|^4+t^2\le4a^4+(1-\delta/2)^2
 =\delta^2/16+(1-\delta/2)^2<1
\]
for small \(\delta>0\). Iterating with \(\delta/2^i\), \(i\ge0\), gives for every \(g\in C_H^1\) near \(P_\sigma\)
\[
 |g(0,\sigma(1-\delta))-g(P_\sigma)|
 \le 4\|\nabla_H g\|_\infty\sum_{i=0}^\infty
       \sqrt{\frac{\delta}{8\cdot2^i}}
 \le C\sqrt\delta .
\]
With \(g=D_\zeta^{m-1}F_0\) and \(\delta=|\tau-\sigma|\), the error is \(O(r^2)=o(r)\) uniformly in \(\zeta\).

Combining the expansions gives
\[
 F_0(z,\tau)=
 \sum_{j+2k\le m}\frac{(\tau-\sigma)^k}{j!\,k!}
 T^k\Big(\sum_\alpha(x^\alpha X_\alpha+y^\alpha Y_\alpha)\Big)^j
 F_0(P_\sigma)+o(r^m),
\]
where \(x^\alpha,y^\alpha\) are fixed coefficients in the differential operator. Each summand is a homogeneous polynomial of degree \(j\) times an analytic function of \(r^4\). Truncation at total degree \(m\) proves the claim.
\end{proof}

\begin{lemma}\label{parity}
Suppose that \(b(z)\) and \(|z|b(z)\) have polynomial expansions through degree \(m\ge1\) at zero with remainders \(o(|z|^m)\). Then \(b(z)=O(|z|^m)\).
\end{lemma}
\begin{proof}
Let \(P_j\) be the first nonzero homogeneous term of \(b\), with \(j<m\). The term \(Q_{j+1}\) of degree \(j+1\) in the expansion of \(|z|b(z)\) satisfies
\[
 (-1)^{j+1}Q_{j+1}(z)=Q_{j+1}(-z)
 =|z|P_j(-z)=(-1)^jQ_{j+1}(z).
\]
Thus \(Q_{j+1}=|z|P_j=0\), a contradiction.
\end{proof}

\begin{proposition}\label{contact}
If the solution of Proposition~\ref{averaged} is locally \(C_H^m\), \(m\ge1\), at \(P_\sigma\), and \(u(P_\sigma)>0\), then \(u(P_\sigma)=c\), all horizontal first derivatives vanish there, and
\begin{equation}\label{contactrate}
 u(z,\tau(z))-c=O(|z|^m).
\end{equation}
\end{proposition}
\begin{proof}
Set \(\beta(v)=v^q-\lambda v\). By Lemma~\ref{patch} and \eqref{normalpolar}, letting \(r\downarrow0\) along \(z=r(a+ib)\), \(|a|^2+|b|^2=1\), gives
\[
 \sigma\sum_\alpha (b_\alpha X_\alpha u(P_\sigma)-a_\alpha Y_\alpha u(P_\sigma))
 = u(P_\sigma)^q-\lambda u(P_\sigma).
\]
Replacing \((a,b)\) by \((-a,-b)\) gives \(\beta(u(P_\sigma))=0\). Hence \(u(P_\sigma)=c\) by positivity, and \(\nabla_Hu(P_\sigma)=0\) by the arbitrariness of \((a,b)\).

On the boundary graph, \eqref{normal} gives
\[
 |z|\beta(u(z,\tau))=\operatorname{Re}\sum_\alpha
 F_{\bar\alpha}(z,\tau)u_\alpha(z,\tau).
\]
By Lemma~\ref{boundary-taylor}, \(u\) and \(u_\alpha\) admit expansions through degrees \(m\) and \(m-1\), respectively. Since \(F_{\bar\alpha}=2(s-it)z^\alpha=O(r)\) and \(\beta\) is smooth near \(c\), both sides admit expansions through degree \(m\), as does \(\beta(u)\). Lemma~\ref{parity} and \(\beta'(c)=L>0\) give
\[
 \tfrac L2|u(z,\tau)-c|\le|\beta(u(z,\tau))|=O(r^m).
\]
\end{proof}

\subsection{Kelvin transformation and positivity at the poles}\label{sec:Kelvin}
Reflection in \(t\) on the lifted ball interchanges the poles and preserves \eqref{weakB}. We work at \(\widehat P_+\). In the half-space coordinates of Subsection~\ref{sec:halfspace}, the translated inversion is
\begin{equation}\label{inv}
 x=I^{-1}(\xi,t)=
 \left(\frac{\xi}{s^2+(t+1)^2},\,\frac{t+1}{s^2+(t+1)^2}-\frac12\right).
\end{equation}
It maps \(B\) onto \(T>0\) and \(\widehat P_+\) to the origin. With
\(\varrho^2=S^2+(T+1/2)^2\) and \(D=\varrho^2|_{T=0}=S^2+1/4\),
\[
 I(x)=\left(\frac{\Xi}{\varrho^2},\frac{T+1/2}{\varrho^2}-1\right).
\]

\begin{lemma}\label{Kelvin}
Let \(H\) be a Poisson extension satisfying \eqref{weakB}. Set \(V=\varrho^{-n}H\circ I\) and \(v=D^{-n/2}h\circ I\) on the respective domains. For all smooth tests supported in \(B_R^+\cup B'_R\),
\begin{equation}\label{weakV}
\begin{aligned}
 \int_{T>0}V\Delta\phi
 &=\int_{T=0}v(-\phi_T)-\int_{T=0}a_L v\phi-\int_{T=0}\phi\dd\nu,\\
 a_L&=\frac{L}{2\sqrt{DS}}+\frac{n}{2D},\qquad \nu=D^{n/2}(I^{-1})_*\mu.
\end{aligned}
\end{equation}
If \(\mu\) has an axisymmetric density with respect to \(\omega_0\,d\sigma\), then
\begin{equation}\label{kelvinsource}
 \frac{d\nu}{d\Xi}
 =\frac{D^{-(n+1)/2}}{2\sqrt S}
 \left(\frac{d\mu}{d(\omega_0\sigma)}\circ I\right)(\Xi,0).
\end{equation}
The same formulas apply to \eqref{Uflux} with \(L=-\lambda\) and \(\dd\mu=\omega_0 J\dd\sigma\).
\end{lemma}
\begin{proof}
For a test \(\phi\) choose \(\psi\) by \(\phi=\varrho^{-n}\psi\circ I\). By the Kelvin identity,
\[
 \Delta\phi=\varrho^{-n-4}(\Delta\psi)\circ I,\qquad
 |\det DI|=\varrho^{-2(n+2)}.
\]
Consequently
\[
 \int_B H\Delta\psi\dd y
 =\int_{T>0}\varrho^{-2(n+2)}(H\circ I)(\Delta\psi\circ I)\dd x
 =\int_{T>0}V\Delta\phi\dd x.
\]
At \(T=0\), \(y=I(\Xi,0)\) satisfies
\[
 I_T=\left(-\frac{\Xi}{D^2},\frac1D-\frac{1}{2D^2}\right)
     =-D^{-1}y,\qquad
 (\varrho^{-n})_T=-\frac n2D^{-n/2-1}.
\]
Since \(|y|=1\), \(y=\nu_y\). It follows that
\[
 \psi =D^{n/2}\phi,\qquad
 \partial_{\nu_y}\psi=D^{n/2+1}\left(-\phi_T-\frac{n}{2D}\phi\right).
\]
Using \(d\sigma_y=D^{-(n+1)}\dd\Xi\), \(h\circ I=D^{n/2}v\) and \(\omega_0\circ I=\sqrt D/(2\sqrt S)\), the terms in \eqref{weakB} become
\[
 \begin{aligned}
 \int_{\partial B}h\,\partial_{\nu_y}\psi\dd\sigma
 &=\int_{T=0}v\left(-\phi_T-\frac n{2D}\phi\right)\dd\Xi,\\
 L\int_{\partial B}\omega_0h\psi\dd\sigma
 &=\int_{T=0}\frac{L}{2\sqrt{DS}}v\phi\dd\Xi,\\
 \int_{\partial B}\psi\dd\mu
 &=\int_{T=0}\phi D^{n/2}\dd((I^{-1})_*\mu).
 \end{aligned}
\]
This proves \eqref{weakV}. Formula \eqref{kelvinsource} follows from
\(D^{n/2}(\omega_0\circ I)D^{-(n+1)}=D^{-(n+1)/2}/(2\sqrt S)\).
The inversion also gives
\[
 |I(x)-\widehat P_+|=\frac{2\rho}{\varrho}.
\]
In particular, the distances are comparable on a fixed small half-ball, where \(\varrho\) is bounded above and away from zero.
\end{proof}

The transformed coefficient has the structure
\begin{equation}\label{analyticb}
 a_L(S)=S^{-1}b_L(\sqrt S),\qquad
 b_L(w)=\frac{Lw}{\sqrt{1+4w^4}}+\frac{2nw^2}{1+4w^4}.
\end{equation}
Thus \(b_L\) is analytic near zero, \(b_L(0)=0\), and \(a_L(S)=O(S^{-1/2})\). The pushforward in \eqref{weakV} is taken on \(\partial B\setminus\{\widehat P_-\}\).

\begin{lemma}\label{polepositive}
Under the assumptions of Proposition~\ref{averaged}, if \(u\) is locally \(C_H^1\) at the chosen pole, then \(u(P_\sigma)>0\).
\end{lemma}
\begin{proof}
By Lemma~\ref{harmonic-lift}, \(U\) is continuous near the chosen pole. If \(h_0(y)=0\) at a nonpolar point \(y=(\xi,t)\) of the cap, then \(s=|\xi|>0\) and
\[
 0=\int_{\mathbb S^{2n-1}} f(\sqrt s\,\zeta,t)\dd\zeta,\qquad f\ge0.
\]
Continuity yields \(f(\sqrt s\,\zeta,t)=0\) for every \(\zeta\), hence \(J(y)=0\). Averaging \eqref{normalpolar} and using Lemma~\ref{patch}, we obtain
\[
 \begin{aligned}
 2a\sqrt{as}\,\frac{d}{da}U(ay)
 &=2\sqrt{as}\,(asw_s+atw_t)(as,at)\\
 &=\int_{\mathbb S^{2n-1}}\mathcal N u(\sqrt{as}\,\zeta,at)\dd\zeta\\
 &\longrightarrow J(y)-\lambda h_0(y)=0,\qquad a\uparrow1.
 \end{aligned}
\]
Thus \(U(ay)=o(1-a)\). The Poisson formula gives
\[
 U(ay)=\frac{1-a^2}{|\mathbb S^{n+1}|}
 \int_{\partial B}\frac{h_0(\eta)}{|ay-\eta|^{n+2}}\dd\sigma_\eta
 \ge 2^{-(n+2)}(1-a)U(0),
\]
a contradiction. Hence \(h_0>0\) on the punctured cap.

For \(V_U=\varrho^{-n}U\circ I\), Lemma~\ref{Kelvin} gives
\[
 -\partial_T V_U+B_\lambda V_U
 =\frac{D^{-(n+1)/2}}{2\sqrt S}J\circ I\ge0,\qquad
 B_\lambda(S):=-a_{-\lambda}(S)=\frac{\lambda}{2\sqrt{DS}}-\frac n{2D}.
\]
For \(S<R\le(\lambda/(2n))^2\), \(D\ge1/4\) implies
\(0\le B_\lambda\le\lambda S^{-1/2}\). In dimension \(d=n+2\) put
\[
 \underline V=1+2\lambda(T\rho^{-1/2}+2\rho^{1/2}).
\]
Since \(\Delta\rho^\alpha=\alpha(\alpha+d-2)\rho^{\alpha-2}\) and
\(\Delta(T\rho^\alpha)=\alpha(\alpha+d)T\rho^{\alpha-2}\),
\[
 \begin{aligned}
 \Delta\underline V
 &=2\lambda\rho^{-3/2}\left(d-\tfrac32-\tfrac12(d-\tfrac12)\frac T\rho\right)
 \ge 2\lambda(d/2-5/4)\rho^{-3/2}>0,\\
 1\le\underline V&\le1+6\lambda\sqrt R\le2,\qquad
 -\partial_T\underline V+B_\lambda\underline V
 \le-2\lambda S^{-1/2}+2B_\lambda\le0
 \quad(T=0),
 \end{aligned}
\]
after decreasing \(R\) so that \(6\lambda\sqrt R\le1\).

The local Kelvin transform preserves \(H^1\). Since
\(|\nabla\underline V|=O(\rho^{-1/2})\), the inner flux on \(\rho=\epsilon\) against a smooth test is \(O(\epsilon^{d-3/2})\). Moreover,
\[
 \underline V\in H^1(B_R^+),\qquad
 \Delta\underline V\in L^{2d/(d+2)}(B_R^+),\qquad
 S^{-1/2}\in L^2(B'_R).
\]
Both \(J\circ I\) and the trace of \(V_U\) are bounded here. By the Sobolev and trace inequalities, the weak identities extend to \(H^1\) tests with zero curved trace. Density follows by even reflection and approximation in \(H^1_0(B_R)\). For every such \(\phi\ge0\),
\[
 \begin{aligned}
 \int_{B_R^+}\nabla V_U\cdot\nabla\phi+\int_{B'_R}B_\lambda V_U\phi&\ge0,\\
 \int_{B_R^+}\nabla\underline V\cdot\nabla\phi+\int_{B'_R}B_\lambda\underline V\phi&\le0.
 \end{aligned}
\]
By positivity in the interior and on the punctured cap,
\(m_0=\tfrac12\min_{\rho=R,\,T\ge0}V_U>0\). Hence
\(\phi=(m_0\underline V-V_U)_+\) has zero curved trace. Subtraction yields
\[
 0\le-\int_{B_R^+}|\nabla\phi|^2-\int_{B'_R}B_\lambda\phi^2\le0.
\]
Thus \(V_U\ge m_0\underline V\) and \(V_U(0)\ge m_0>0\). Inverting and undoing the reflection gives \(u(P_\sigma)>0\).
\end{proof}

\subsection{Interior decay estimates}
By Lemma~\ref{layer}, the weak trace of a harmonic function \(V\) with locally integrable trace \(v\) and flux \(g\) satisfies
\begin{equation}\label{localtraceid}
 v(\Xi)=A(\Xi,0)+\frac{2}{n|\mathbb S^{n+1}|}
 \int |\Xi-y|^{-n}\chi(y)g(y)\dd y
\end{equation}
almost everywhere near zero. Here \(A\) is the even harmonic part of \(W(\Xi,T)=V(\Xi,|T|)\).

\begin{lemma}\label{potential}
In the preceding representation, suppose \(V\) is axisymmetric and \(g=O(S^\beta)\) for some \(\beta\ge0\). For \(0<\gamma<\beta+1\), one has
\[
 W(x)=\sum_{\substack{0\le j<\gamma\\j\ {\rm even}}}P_j(x)+O(\rho^\gamma),
\]
where each \(P_j\) is an axisymmetric homogeneous harmonic polynomial of degree \(j\), even in \(T\). If \(v=O(S^\alpha)\), then \(P_j=0\) for \(j<\min\{\alpha,\gamma\}\).
\end{lemma}
\begin{proof}
For a rotation \(O\) of \(\Xi\), subtract the rotated weak identity from the original one and take \(\phi=\chi_0(T)(\phi_0(\Xi)-T\phi_1(\Xi))\), with \(\chi_0=1\) near zero. Then
\[
 \int_{B'_R}(v-v\circ O)\phi_1\dd\Xi
 =\int_{B'_R}(g-g\circ O)\phi_0\dd\Xi
 \qquad(\phi_0,\phi_1\in C_c^\infty(B'_R)).
\]
Thus \(v,g\) are axisymmetric. With radial \(\chi\) the functions \(A,P\) in Lemma~\ref{layer} are even in \(T\) and invariant under \(\Xi\mapsto-\Xi\), so only even degrees occur.

Choose \(\operatorname{supp}\chi\subset B'_R\) where \(|g(y)|\le C|y|^\beta\), and put \(k=\lfloor\gamma\rfloor\). For \(|y|>2\rho\), expand \(\Gamma(x-(y,0))\) in \(x\) through degree \(k\). The near part, the integrated Taylor remainder and the contribution of the omitted near part to the coefficients of degrees \(j\le k\) satisfy, respectively,
\[
 \begin{aligned}
 \int_{|y|\le2\rho}|\Gamma(x-(y,0))\chi g|\dd y
 &\le C\rho^\beta\int_{|\Xi-y|\le3\rho}|\Xi-y|^{-n}\dd y
 \le C\rho^{\beta+1},\\
 \rho^{k+1}\int_{2\rho<|y|<R}|y|^{-n-k-1+\beta}\dd y
 &\le C\rho^{k+1}\int_{2\rho}^R r^{\beta-k-1}\dd r
 =O(\rho^\gamma),\\
 \rho^j\int_{|y|\le2\rho}|y|^{-n-j+\beta}\dd y
 &\le C\rho^j\int_0^{2\rho}r^{\beta-j}\dd r
 =O(\rho^{\beta+1}).
 \end{aligned}
\]
Here \(|D^{k+1}\Gamma(x-(y,0))|\le C_k|y|^{-n-k-1}\) on the far region, and \(\gamma<\beta+1\) also covers the logarithmic case. Each Taylor term of the kernel is harmonic in \(x\). Adding the expansion of \(A\) and absorbing any term of degree \(\gamma\) into the error gives the first assertion.

The trace estimate forces \(P_j(\Xi,0)=0\) for \(j<\min\{\alpha,\gamma\}\) by uniqueness of the polynomial coefficients. Writing \(P_j=\sum_i T^{2i}B_i(\Xi)\), we have \(B_0=0\) and
\[
 (2i+2)(2i+1)B_{i+1}=-\Delta_\Xi B_i .
\]
Thus all \(B_i\) vanish.
\end{proof}

\begin{proposition}\label{upgrade}
Let \(u\) satisfy the global weak hypotheses of Theorem~\ref{main}. Fix an integer \(p\ge1\), set \(m=m(p)\), and assume that for some pole \(P_\sigma\)
\[
 |f(z,\tau(z))-c|\le C|z|^m\quad d\sigma_H\text{-almost everywhere on a cap about }P_\sigma.
\]
Then \(H=U-c\) extends continuously to a relative neighborhood of the corresponding lifted pole \(\widehat P_\sigma\) and \(H(x)=O(|x-\widehat P_\sigma|^p)\) there. In particular, local \(C_H^m\) regularity of \(u\) at the original characteristic point \(P_\sigma\) suffices.
\end{proposition}
\begin{proof}
By Proposition~\ref{averaged}, Fubini's theorem and Taylor's formula at \(c>0\),
\[
 \begin{aligned}
 |h|&\le\av|f-c|\le Cs^{m/2},\\
 0\le\Phi_f&\le C\av(|f-c|^2)\le Cs^m .
 \end{aligned}
\]
Since \(s=S/D\) on the plane, Lemma~\ref{Kelvin} gives
\[
 v=O(S^{m/2}),\qquad
 g=-\partial_T V=a_Lv+\frac{d\nu}{d\Xi}
   =a_Lv+O(S^{m-1/2})
\]
in the weak sense. In particular \(g\) is bounded near zero and Lemma~\ref{layer} gives continuity up to the plane.

Put \(\alpha_i=\min\{p,m/2+i/4\}\), \(i\ge0\). By \eqref{morder},
\[
 m\ge p,\qquad
 j\ \text{even},\quad 0\le j<p
 \quad\Longrightarrow\quad
 j\le2\lfloor(p-1)/2\rfloor<m/2 .
\]
Suppose \(v=O(S^{\alpha_i})\) and \(\alpha_i<p\). Then \(g=O(S^{\alpha_i-1/2})\) by \eqref{analyticb}. Since \(\alpha_{i+1}<\alpha_i+1/2\), Lemma~\ref{potential} yields
\[
 V(x)=\sum_{\substack{0\le j<\alpha_{i+1}\\j\ {\rm even}}}P_j(x)
       +O(\rho^{\alpha_{i+1}})=O(\rho^{\alpha_{i+1}}),
\]
as every such \(j\) satisfies \(j<m/2\le\alpha_i\). Restriction to the plane gives \(v=O(S^{\alpha_{i+1}})\). Since \(p-m/2\le3/2\), the iteration reaches \(p\) in at most six steps. Inversion proves the claim for \(H\). Under the differentiability hypothesis the contact estimate follows from Lemma~\ref{polepositive} and Proposition~\ref{contact}.
\end{proof}

\section{Singular harmonic functions and negative moment estimates}\label{sec:singular}

\subsection{Construction of singular harmonic functions}\label{sec:tests}
In this section we allow any real coefficient
\begin{equation}
 a(S)=S^{-1}b(\sqrt S),\qquad b(w)=\sum_{\ell\ge1}b_\ell w^\ell ,
\end{equation}
with \(b\) real analytic near zero. For \eqref{weakV}, \(b=b_L\) in \eqref{analyticb}.

\begin{proposition}\label{tests}
Fix \(0<\delta<1/4\) and \(n\ge1\). There exist constants \(0<R_*<1\), \(D_*>1\), and \(C>0\), depending only on \(n,b,\delta\), such that \(D_*\sqrt{R_*}<1/2\) and the following holds. For each integer \(k\ge0\) there is a real axisymmetric harmonic function \(K_k\) on \(B_{R_*}^+\), smooth up to \(B'_{R_*}\setminus\{0\}\). Define its Robin residual by
\[
 r_k(S)=\left.(-\partial_T-a(S))K_k\right|_{T=0}.
\]
For \(0<S<R_*\) on the plane and \(0<\rho<R_*\) in the half-ball, we have
\begin{align}
 \tfrac12S^{-n-2k}&\le K_k(S,0)\le \tfrac32S^{-n-2k},\label{testtrace}\\
 |K_k|+\rho|\nabla K_k|&\le C(1+k)^{n/2+1}\rho^{-n-2k-\delta},\label{testgrowth}\\
 |r_k(S)|&\le C D_*^{4k}S^{1/2-\delta}.\label{testerror}
\end{align}
Let \(Q_{2k}\) be the even axisymmetric spherical harmonic of degree \(2k\), normalized to equal one at the equator, and let \(K_k^0=\rho^{-n-2k}Q_{2k}(T/\rho)\). For fixed \(k\), one also has
\begin{equation}\label{testleading}
 |K_k-K_k^0|+\rho|\nabla(K_k-K_k^0)|
 \le C_k\rho^{-n-2k+1/2-\delta}.
\end{equation}
\end{proposition}

\begin{proof}
\emph{Analytic continuation in the degree.}
Let \(dm\) be the probability measure invariant under rotations of \(\mathbb S^n\). For \(\operatorname{Re}\tau>1\), define
\begin{align}
 P_\tau(\Xi,T)
 &=\int_{\mathbb S^n}(T+i\Xi\cdot\eta)^\tau\dd m(\eta)
   =\rho^\tau Z_\tau(T/\rho),\label{angularint}\\
 Z_\tau(x)&=\int_{\mathbb S^n}(x+i\sqrt{1-x^2}\,\eta_1)^\tau\dd m(\eta).\notag
\end{align}
We use the logarithm with argument in \([-\pi/2,\pi/2]\) and extend the power to zero by continuity. For \(L_0=T+i\Xi\cdot\eta\), the identities \(\Delta L_0=0\) and \(\sum_i(\partial_i L_0)^2=0\) give \(\Delta L_0^\tau=0\) in \(T>0\). The integrand and its first derivatives extend continuously to the plane. Homogeneity and the spherical Laplace formula give
\begin{equation}\label{angularode}
 (1-x^2)Z_\tau''-(n+1)xZ_\tau'+\tau(\tau+n)Z_\tau=0,\qquad Z_\tau(1)=1.
\end{equation}
The binomial expansion in \(i\sqrt{1-x^2}\,\eta_1/x\) converges near \(x=1\). The odd powers average to zero, so \(Z_\tau\) is analytic there. The regular solution of \eqref{angularode} therefore has the hypergeometric representation
\begin{equation}\label{angularhyp}
 Z_\tau(x)={}_2F_1\left(-\tau,\tau+n;\frac{n+1}{2};\frac{1-x}{2}\right).
\end{equation}
Indeed, in \(y=(1-x)/2\), the coefficients satisfy \(A_0=1\) and
\[
 (j+1)(j+(n+1)/2)A_{j+1}=(j-\tau)(j+\tau+n)A_j .
\]
The recurrence identifies the series with \eqref{angularint}, including the terminating cases. Since \(0\le(1-x)/2\le1/2\), the series and its derivatives converge locally uniformly in \(\tau\) on a neighborhood of \(0\le x\le1\). Hence \eqref{angularhyp} defines \(Z_\tau\) for all complex \(\tau\), with
\[
 Z_{-n-\tau}=Z_\tau,\qquad Z_{\bar\tau}=\overline{Z_\tau}.
\]
It follows from \eqref{angularode} that \(\rho^{-n-\tau}Z_\tau(T/\rho)\) is harmonic and smooth up to the plane away from the origin.

\emph{Normalization and possible resonances.}
If \(Z_\tau'(0)=0\) or \(Z_\tau(0)=0\), even or odd reflection across the equator, respectively, gives a weak spherical eigenfunction. By elliptic regularity and the spectrum of \(-\Delta_{\mathbb S^{n+1}}\), this is a zonal harmonic of some degree \(\ell\), with
\[
 \tau(\tau+n)=\ell(\ell+n),\qquad
 Z_\tau(-x)=(-1)^\ell Z_\tau(x)
\]
for the reflected function. The degree is even in the Neumann case and odd in the Dirichlet case. Conversely, the zonal harmonic normalized at the pole agrees with \eqref{angularhyp} for \(\tau=\ell\) and \(\tau=-n-\ell\). Thus
\begin{align}
 Z_\tau'(0)=0&\iff \tau\in\{2j,-n-2j:j\ge0\},\label{NeumannZeros}\\
 Z_\tau(0)=0&\iff \tau\in\{2j+1,-n-2j-1:j\ge0\}.\label{DirichletZeros}
\end{align}
Define
\[
 G_\tau=-\frac{Z_\tau}{Z_\tau'(0)},\qquad
 Q_\tau=\frac{Z_\tau}{Z_\tau(0)}
\]
where their denominators are nonzero. On the plane,
\begin{equation}\label{unitnormal}
 -\partial_T[\rho^{-n-\tau}G_\tau(T/\rho)]_{T=0}=S^{-n-\tau-1}.
\end{equation}
Let \(\tau=\kappa+\zeta\), where \(\kappa\in\tfrac12\mathbb Z\), \(\kappa\ge-n-1\), and \(|\zeta|=\delta<1/4\). By \eqref{NeumannZeros}--\eqref{DirichletZeros}, the denominators do not vanish on these circles, and their only possible zero in each disk is its center. For \(\kappa\ge2\), \eqref{angularint} gives
\begin{align}
 M_\tau=\int_{\mathbb S^n}|\eta_1|^\tau\dd m
 &=\frac{\Gamma((\tau+1)/2)\Gamma((n+1)/2)}
         {\sqrt\pi\Gamma((n+\tau+1)/2)},\label{betaangular}\\
 Z_\tau(0)&=\cos(\pi\tau/2)M_\tau,\qquad
 Z_\tau'(0)=\tau\sin(\pi\tau/2)M_{\tau-1}.\label{sinangular}
\end{align}
Here \(\eta_1\) has density proportional to \((1-x^2)^{(n-2)/2}\). By Stirling's formula and periodicity,
\[
 |M_\tau|\asymp |M_{\tau-1}|\asymp(1+\kappa)^{-n/2},\qquad
 \inf_{\substack{\kappa\in\frac12\mathbb Z\\|\zeta|=\delta}}
 |\sin(\pi(\kappa+\zeta)/2)|>0.
\]
Consequently,
\[
 |Z_\tau'(0)|\gtrsim(1+\kappa)^{1-n/2},\qquad
 |G_\tau(0)|\le C(1+\kappa)^{-1}.
\]
By \eqref{angularint} and the product rule,
\[
 \begin{aligned}
 |P_\tau|+\rho|\nabla P_\tau|
 &\le C(1+\kappa)\rho^{\operatorname{Re}\tau},\\
 \frac{|\rho^{-n-2\tau}P_\tau|+\rho|\nabla(\rho^{-n-2\tau}P_\tau)|}{|Z_\tau'(0)|}
 &\le C(1+\kappa)^{n/2}\rho^{-n-\operatorname{Re}\tau}.
 \end{aligned}
\]
On the finitely many remaining circles with \(-n-1\le\kappa<2\), \eqref{angularhyp} and \eqref{NeumannZeros} give
\(\sup\|Z_\tau\|_{C^1([0,1])}<\infty\) and \(\inf|Z_\tau'(0)|>0\).
Thus, with the angular factors evaluated at \(T/\rho\),
\begin{equation}\label{Gbound}
 |G_\tau(0)|\le C_0,\qquad
 |\rho^{-n-\tau}G_\tau|+\rho|\nabla(\rho^{-n-\tau}G_\tau)|
 \le C(1+|\kappa|)^{n/2}\rho^{-n-\kappa-\delta},\quad 0<\rho\le1.
\end{equation}
By \eqref{DirichletZeros}, \(Q_{2k+\zeta}\) is holomorphic on \(|\zeta|\le\delta\). Equation \eqref{sinangular} and compactness for the finitely many small \(k\) give
\[
 \inf_{|\zeta|=\delta}|Z_{2k+\zeta}(0)|\gtrsim(1+k)^{-n/2}.
\]
The same product estimate therefore yields
\begin{equation}\label{Qbound}
 |\rho^{-n-2k-\zeta}Q_{2k+\zeta}|
 +\rho|\nabla(\rho^{-n-2k-\zeta}Q_{2k+\zeta})|
 \le C(1+k)^{n/2+1}\rho^{-n-2k-\delta}.
\end{equation}
The constants in \eqref{Gbound}--\eqref{Qbound} are uniform in the centers and in \(k\).

\emph{Correction of the boundary traces.}
Fix \(k\ge0\), set \(J_k=4k+2n+2\), and put
\(\kappa_j=2k-j/2\), \(\tau_j=\kappa_j+\zeta\) for \(0\le j\le J_k\).
Define \(t_0=1\),
\begin{equation}\label{testrecursion}
 c_\ell=\sum_{j=0}^{\min(J_k,\ell-1)}b_{\ell-j}t_j,\quad \ell\ge1\qquad\text{and}\qquad
 t_j=G_{\tau_j}(0)c_j,\quad 1\le j\le J_k.
\end{equation}
Since \(-n-1\le\kappa_j\le2k\), these coefficients are meromorphic on \(|\zeta|\le\delta\) with possible poles only at zero. Choose \(D_*>1\) so that
\[
 B_{D_*}=\sum_{\ell\ge1}|b_\ell|D_*^{-\ell}<\infty,\qquad
 C_0 B_{D_*}\le\tfrac12 .
\]
For \(|\zeta|=\delta\) we have
\begin{equation}\label{recursionbounds}
 |t_j|\le D_*^j,\quad 0\le j\le J_k\qquad\text{and}\qquad
 |c_\ell|\le B_{D_*}D_*^\ell,\quad \ell\ge1.
\end{equation}
Indeed, assuming the bound on the preceding \(t_j\), we obtain
\[
 D_*^{-\ell}|c_\ell|
 \le \sum_{j=0}^{\min(J_k,\ell-1)}
      |b_{\ell-j}|D_*^{-(\ell-j)}
 \le B_{D_*},\qquad
 D_*^{-\ell}|t_\ell|\le C_0B_{D_*},\qquad 1\le\ell\le J_k.
\]
This proves \eqref{recursionbounds} by induction. Since
\(b(w)\sum_{j=0}^{J_k} t_jw^j=\sum_{\ell\ge1}c_\ell w^\ell\),
\begin{equation}\label{correctiontail}
 \sum_{\ell>J_k}|c_\ell|w^\ell\le
 B_{D_*}\frac{(D_*w)^{J_k+1}}{1-D_*w},\qquad 0\le D_*w<1.
\end{equation}
Set
\[
 K_{k,\zeta}=\rho^{-n-\tau_0}Q_{\tau_0}
    +\sum_{j=1}^{J_k}c_j\rho^{-n-\tau_j}G_{\tau_j},\qquad
 K_k=\FP_{\zeta=0}K_{k,\zeta}
    :=\frac1{2\pi i}\int_{|\zeta|=\delta}K_{k,\zeta}\frac{\dd\zeta}{\zeta}.
\]
The positively oriented integral extracts the constant Laurent coefficient. On closed half-annuli the angular representation allows differentiation under the integral for each fixed \(k\). Hence \(\Delta K_k=0\) for \(T>0\), and \(K_k\) is smooth up to the punctured plane. Since \(K_{k,\bar\zeta}=\overline{K_{k,\zeta}}\), \(K_k\) is real. For any function meromorphic in the disk with at most a pole at zero,
\begin{equation}\label{FPbound}
 |\FP_{\zeta=0}h|\le\sup_{|\zeta|=\delta}|h(\zeta)|.
\end{equation}
In particular, the bound is independent of the pole order. It controls all logarithmic terms produced by the finite part of \(S^{-\zeta}t_j\) at a resonance.

Since
\[
 K_{k,\zeta}(S,0)=S^{-n-2k-\zeta}\sum_{j=0}^{J_k}t_j S^{j/2},
 \qquad \FP_{\zeta=0}S^{-\zeta}=1,
\]
\eqref{recursionbounds} and \eqref{FPbound} give
\begin{equation}\label{traceFP}
 |S^{n+2k}K_k(S,0)-1|
 \le S^{-\delta}\sum_{j=1}^{J_k}(D_*\sqrt S)^j
 \le\frac{D_*S^{1/2-\delta}}{1-D_*\sqrt S}.
\end{equation}
Choose \(R_*<1\) so the coefficient expansion holds and
\[
 D_*\sqrt{R_*}<\tfrac12,\qquad 2D_*R_*^{1/2-\delta}\le\tfrac12 .
\]
Both conditions can be met since \(1/2-\delta>0\). By \eqref{traceFP}, the two-sided bound \eqref{testtrace} holds for every \(k\).

The outward normal coefficient of the initial term is
\(\gamma_0(\zeta)=-Z_{2k+\zeta}'(0)/Z_{2k+\zeta}(0)\).
Since \(\gamma_0\) is holomorphic and \(\gamma_0(0)=0\), \(\FP[\gamma_0(\zeta)S^{-\zeta}]=0\). The unit normalizations of the correction terms give
\begin{equation}\label{robinbracket}
 \left.(-\partial_T-a)K_{k,\zeta}\right|_{T=0}
 =S^{-n-2k-\zeta-1}
 \left(\gamma_0+\sum_{j=1}^{J_k} c_j S^{j/2}
             -b(\sqrt S)\sum_{j=0}^{J_k} t_j S^{j/2}\right).
\end{equation}
By \eqref{testrecursion} all terms of degrees \(1,\ldots,J_k\) in \(\sqrt S\) cancel. Taking the finite part gives
\begin{equation}\label{robinexact}
 r_k(S)=-\FP_{\zeta=0}\left[S^{-n-2k-\zeta-1}
                      \sum_{\ell>J_k}c_\ell(\zeta)S^{\ell/2}\right].
\end{equation}
Here \(|S^{-\zeta}|\le S^{-\delta}\) on the circle, and \(J_k+1=4k+2n+3\). Thus \eqref{correctiontail} and \eqref{FPbound} give
\begin{equation}\label{robinremainder}
 |r_k(S)|
 \le 2B_{D_*}D_*^{J_k+1}S^{-n-2k-1-\delta+(J_k+1)/2}
 \le C D_*^{4k}S^{1/2-\delta}.
\end{equation}
Here \(-n-2k-1+(J_k+1)/2=1/2\), and \(D_*^{2n+3}\) is independent of \(k\).

For the interior bound, \eqref{Gbound} and \eqref{recursionbounds} show that the \(j\)-th correction satisfies
\begin{align*}
 &|c_j\rho^{-n-\tau_j}G_{\tau_j}|
     +\rho|\nabla(c_j\rho^{-n-\tau_j}G_{\tau_j})|\\
 &\quad\le C B_{D_*}D_*^j(1+|\kappa_j|)^{n/2}\rho^{-n-\kappa_j-\delta}
 \le C B_{D_*}(1+k)^{n/2}\rho^{-n-2k-\delta}(D_*\sqrt\rho)^j .
\end{align*}
The initial term is holomorphic at zero with finite part \(K_k^0\). Since
\[
 \sum_{j=1}^{J_k}(D_*\sqrt\rho)^j
 \le\frac{D_*\sqrt\rho}{1-D_*\sqrt\rho}\le2D_*\sqrt\rho,
\]
\eqref{FPbound} gives
\[
 |K_k-K_k^0|+\rho|\nabla(K_k-K_k^0)|
 \le C(1+k)^{n/2}\rho^{-n-2k+1/2-\delta}.
\]
This proves \eqref{testleading} and, together with \eqref{Qbound}, \eqref{testgrowth}.
\end{proof}

\subsection{Negative moment estimates}\label{sec:moments}
Keep the notation of Proposition~\ref{tests}. Suppose \(V\) is harmonic in a half-ball and locally integrable up to its flat face. Assume that \(v,av\in L^1_{\rm loc}\) on the face and that a finite nonnegative measure \(\nu\) there satisfies
\begin{equation}\label{weakmoment}
 \int_{T>0}V\Delta\phi=\int_{T=0}v(-\partial_T\phi)
                  -\int_{T=0}av\phi-\int_{T=0}\phi\,\dd\nu.
\end{equation}
Here \(\phi\) is any smooth test supported away from the curved face. Set
\[
 A_R=\|V\|_{L^1(B_R^+)}+\|v\|_{L^1(B_R')}.
\]

\begin{proposition}\label{moments}
Fix \(R<R_*\) with the closed half-ball in the region of the equation. If \(V=O(\rho^p)\) and \(v=O(S^p)\) near zero for \(p>0\), then \(\nu(\{0\})=0\), and for each integer \(k\ge0\) with \(p>2k+\delta\),
\begin{equation}\label{moment}
 \int_{B_{R/2}'} S^{-n-2k}\dd\nu
 \le C_R A_R(1+k)^{n/2+1}(R/2)^{-2k}.
\end{equation}
The constant does not depend on \(p\), the constant in the decay estimate, or its neighborhood. If \(\chi\) is a smooth radial cutoff supported in \(\rho<R_*\), equal to one near zero, with support in the region of this local problem, then under the same restriction on \(p,k\)
\begin{equation}\label{singid}
 \int\chi K_k\dd\nu=\int_{T=0}\chi v r_k-\int_{T>0}V\Delta(\chi K_k).
\end{equation}
\end{proposition}
\begin{proof}
Let \(0\le\theta_\epsilon\le1\) be radial, equal to one for \(\rho\le\epsilon\) and zero for \(\rho\ge2\epsilon\), with \(|\Delta\theta_\epsilon|\le C\epsilon^{-2}\). Since \(\partial_T\theta_\epsilon=0\) on \(T=0\) and \(a=O(S^{-1/2})\), \eqref{weakmoment} gives
\[
 \begin{aligned}
 0\le\nu(\{0\})&\le\int\theta_\epsilon\dd\nu
 =-\int V\Delta\theta_\epsilon-\int av\theta_\epsilon\\
 &\le C_V\left(\epsilon^{p-2}|B_{2\epsilon}^+|
       +\int_{B_{2\epsilon}'}S^{p-1/2}\dd\Xi\right)\\
 &\le C_V(\epsilon^{n+p}+\epsilon^{n+p+1/2})\longrightarrow0.
 \end{aligned}
\]

Choose smooth radial cutoffs \(0\le\chi_R,\eta_\epsilon\le1\). Let \(\chi_R=1\) for \(\rho\le R/2\) and zero near and beyond \(R\), and let \(\eta_\epsilon=0\) for \(\rho\le\epsilon\) and one for \(\rho\ge2\epsilon\). Their derivatives of orders \(j=1,2\) are bounded by \(C_jR^{-j}\) and \(C_j\epsilon^{-j}\), respectively. Put \(\zeta=\chi_R\eta_\epsilon\). Since \(\partial_T\zeta=0\) on the plane, testing with \(\zeta K_k\) gives
\begin{equation}
 \int\zeta K_k\dd\nu=\int_{T=0}\zeta v r_k-\int_{T>0}V\Delta(\zeta K_k).
\end{equation}
As \(K_k\) is harmonic, \(\Delta(\zeta K_k)=K_k\Delta\zeta+2\nabla\zeta\cdot\nabla K_k\). On the inner half-annulus, \eqref{testgrowth} gives
\begin{align*}
 \left|\int_{\epsilon<\rho<2\epsilon,\,T>0} V\Delta(\eta_\epsilon K_k)\right|
 &\le C_{V,k}\epsilon^p\epsilon^{-n-2k-\delta-2}\epsilon^{n+2}\\
 &= C_{V,k}\epsilon^{p-2k-\delta}.
\end{align*}
For fixed \(V,k\) this tends to zero. On the outer half-annulus, \eqref{testgrowth} and \eqref{testerror} give
\[
 \begin{aligned}
 \left|\int_{R/2<\rho<R,\,T>0}V\Delta(\chi_R K_k)\right|
 &\le C_R(1+k)^{n/2+1}(R/2)^{-2k}\|V\|_{L^1(B_R^+)},\\
 \left|\int_{T=0}\zeta v r_k\right|
 &\le C_R D_*^{4k}\|v\|_{L^1(B_R')}
 \le C_R(R/2)^{-2k}\|v\|_{L^1(B_R')},
 \end{aligned}
\]
since \(D_*\sqrt{R_*}<1/2\). By Fatou's lemma, \eqref{testtrace} and \(\nu(\{0\})=0\),
\[
 \tfrac12\int_{B'_{R/2}}S^{-n-2k}\dd\nu
 \le\liminf_{\epsilon\downarrow0}\int\chi_R\eta_\epsilon K_k\dd\nu
 \le C_RA_R(1+k)^{n/2+1}(R/2)^{-2k}.
\]
The constant in the decay assumption occurs only in the vanishing inner terms.

By \eqref{testtrace} and \eqref{moment}, \(\chi_R K_k\in L^1(d\nu)\), and \(\chi_R v r_k\in L^1(d\Xi)\) by \eqref{testerror}. Dominated convergence on the plane and the inner half-annulus estimate give \eqref{singid} for \(\chi_R\). For general \(\chi\), apply \eqref{weakmoment} to \((\chi-\chi_R)K_k\), which vanishes near zero.
\end{proof}

\begin{corollary}\label{infinite}
If \(V=O(\rho^p)\) and \(v=O(S^p)\) for every positive integer \(p\), then \(\nu\) vanishes on \(B_{R/2}'\).
\end{corollary}
\begin{proof}
For \(0<r<R/2\), \eqref{moment} gives
\[
 \nu(B'_r)\le C_RA_Rr^n(1+k)^{n/2+1}(2r/R)^{2k}
 \longrightarrow0,\qquad k\to\infty.
\]
Let \(r\uparrow R/2\).
\end{proof}

Under the local sign condition, the vanishing order can be arbitrarily large. For each integer \(m\ge0\), the polynomial
\begin{equation}\label{localexample}
 V_m(\Xi,T)=-\sum_{j=0}^m\frac{(-1)^j T^{2j+1}}{(2j+1)!}
                  \Delta_\Xi^j|\Xi|^{2m}
\end{equation}
is homogeneous of degree \(2m+1\). The \(\Delta_\Xi\) term of summand \(j\) cancels the second \(T\)-derivative of summand \(j+1\), and \(\Delta_\Xi^{m+1}|\Xi|^{2m}=0\). Thus \(V_m\) is harmonic, with zero trace and \(-\partial_TV_m(\Xi,0)=S^{2m}\ge0\).

\section{Proof of Theorem~\ref{lifted-main}}\label{sec:mainlift}

\subsection{Compactness}\label{sec:compact}
Put \(N=n+1=\dim\partial B\), and write \(L^p_{\omega_0}=L^p(\partial B,\omega_0\dd\sigma)\).

\begin{proposition}\label{compact}
Let \(H_j\) be Poisson extensions of traces \(h_j\in L^1_{\omega_0}\) satisfying \eqref{weakB} with \(\mu_j\ge0\) for the same \(L>0\). Suppose
\begin{equation}\label{seqnorm}
 \int_{\partial B}\omega_0|h_j|\dd\sigma=1.
\end{equation}
Then a subsequence satisfies
\begin{align}
 h_j&\longrightarrow h &&\text{in }L^1_{\omega_0},\label{seqtrace}\\
 H_j&\longrightarrow H &&\text{in }L^1(B)\text{ and }C^\infty_{\rm loc}(B),\label{seqvol}\\
 \mu_j&\rightharpoonup^*\mu\ge0.\label{seqmeas}
\end{align}
Here \(H\) is the Poisson extension of \(h\) and satisfies \eqref{weakB} with the indicated trace and measure, and \(\|h\|_{L^1_{\omega_0}}=1\). If each \(H_j\) is axisymmetric, so is \(H\).
\end{proposition}
\begin{proof}
Testing \eqref{weakB} with one gives
\begin{equation}\label{measnorm}
 0\le\mu_j(\partial B)=-L\int_{\partial B}\omega_0h_j\dd\sigma\le L.
\end{equation}
Put \(g_j=L\omega_0h_j\dd\sigma+\mu_j\). By \eqref{seqnorm} and \eqref{measnorm},
\[
 g_j(\partial B)=0,\qquad
 \|g_j\|_{\rm TV}\le L\|h_j\|_{L^1_{\omega_0}}+\mu_j(\partial B)\le 2L,
 \qquad \|h_j\|_1\le2.
\]
Passing to a subsequence, we have
\(g_j\rightharpoonup^*g\), \(\mu_j\rightharpoonup^*\mu\ge0\), and
\(\overline h_j\to\overline h\), where the bars denote ordinary spherical means.

\emph{The inverse Dirichlet-to-Neumann kernel.}
Let \(P(r\theta,\eta)=(1-r^2)/(|\mathbb S^N||r\theta-\eta|^{N+1})\) be the Poisson kernel of the ball and define for \(\theta\ne\eta\)
\begin{equation}\label{inversekernel}
 G(\theta,\eta)=\int_0^1\left(P(r\theta,\eta)-\frac1{|\mathbb S^N|}\right)\frac{\dd r}{r}.
\end{equation}
This kernel is continuous off the diagonal and satisfies
\begin{equation}\label{kernelpointwise}
 |G(\theta,\eta)|\le C_N(1+|\theta-\eta|^{1-N}).
\end{equation}
For \(0<r<1/2\), the subtraction is uniformly \(O(r)\). For \(r\ge1/2\), use \(|r\theta-\eta|^2=(1-r)^2+r|\theta-\eta|^2\). With \(a=|\theta-\eta|\) and \(t=1-r\), the potentially singular integral is bounded by
\[
 C\int_0^{1/2}\frac{t\,\dd t}{(t^2+a^2)^{(N+1)/2}}\le C a^{1-N},
\]
since \(N\ge2\). This justifies continuity off the diagonal by dominated convergence on compact subsets. For each spherical harmonic \(Y_\ell\) of degree \(\ell\ge1\),
\[
 \int_{\mathbb S^N}P(r\theta,\eta)Y_\ell(\theta)\dd\sigma_\theta
 = r^\ell Y_\ell(\eta),\qquad
 \int_{\mathbb S^N}G(\theta,\eta)Y_\ell(\theta)\dd\sigma_\theta
 = \ell^{-1}Y_\ell(\eta).
\]
The interchange of integrals follows from
\[
 \int_0^1\!\int_{\mathbb S^N}
 \left|P(r\theta,\eta)-\frac1{|\mathbb S^N|}\right|\dd\sigma_\theta
 \frac{\dd r}{r}
 \le C\int_0^{1/2}\dd r+2\int_{1/2}^1\frac{\dd r}{r}<\infty.
\]
In particular \(G\) has mean zero. Testing \eqref{weakB} with the harmonic polynomial of trace \(Y_\ell\) gives
\[
 \ell\int_{\partial B}h_jY_\ell\dd\sigma=\int_{\partial B}Y_\ell\dd g_j.
\]
By uniqueness of the spherical harmonic coefficients for integrable functions, using density of polynomials in continuous functions on the sphere,
\begin{equation}\label{trace-kernel}
 h_j(\theta)=\overline h_j+\int_{\partial B}G(\theta,\eta)\dd g_j(\eta)
 \quad\text{a.e.}
\end{equation}
The right side is integrable by \eqref{kernelpointwise} and Fubini.

\emph{Compactness in the singularly weighted trace space.}
Since near a pole \(\dd\sigma\asymp s^{N-1}\dd s\dd\omega\), we have \(\omega_0\in L^b\) for \(1\le b<2N\). Choose \(N<b<2N\) and let \(b'=b/(b-1)\) so \((N-1)b'<N\). H\"older's inequality and \eqref{kernelpointwise} give
\begin{align}
 \sup_{\eta}\int_{|\theta-\eta|<\epsilon}\omega_0(\theta)
        |G(\theta,\eta)|\dd\sigma_\theta
 &\le C\left(\epsilon^{N/b'}+\epsilon^{N/b'-(N-1)}\right)\notag\\
 &\le C\epsilon^{1-N/b}\longrightarrow0.\label{kernelweighted}
\end{align}
Let \(G_\epsilon\) be a continuous truncation of \(G\), zero for
\(|\theta-\eta|\le\epsilon\) and equal to \(G\) for \(|\theta-\eta|\ge2\epsilon\), with \(|G_\epsilon|\le |G|\).
For fixed \(\epsilon\), weak star convergence and dominated convergence give
\[
 \left\|\int_{\partial B}G_\epsilon(\cdot,\eta)\dd(g_j-g)(\eta)
 \right\|_{L^1_{\omega_0}}\longrightarrow0.
\]
Setting \(h=\overline h+\int_{\partial B}G(\cdot,\eta)\dd g(\eta)\), we obtain from \eqref{trace-kernel}--\eqref{kernelweighted}
\[
 \begin{aligned}
 \limsup_{j\to\infty}\|h_j-h\|_{L^1_{\omega_0}}
 &\le 4L\sup_\eta\int_{\partial B}
       \omega_0(\theta)|G-G_\epsilon|(\theta,\eta)\dd\sigma_\theta\\
 &\le C L\epsilon^{1-N/b}\longrightarrow0,\qquad\epsilon\downarrow0.
 \end{aligned}
\]
Thus \(\|h\|_{L^1_{\omega_0}}=1\).

Let \(H\) be the Poisson extension of \(h\). By rotation invariance and Fubini,
\[
 \begin{aligned}
 \int_B P(x,\eta)\dd x&=\frac{|B|}{|\mathbb S^N|}=\frac1{N+1},\\
 \|H_j-H\|_{L^1(B)}
 &\le\frac{\|h_j-h\|_{L^1(\partial B)}}{N+1}
 \le\frac{2}{N+1}\|h_j-h\|_{L^1_{\omega_0}}\longrightarrow0.
 \end{aligned}
\]
Interior harmonic estimates give \(C^\infty_{\rm loc}\) convergence, and the Poisson kernel recovers \(h\) in radial \(L^1\). Passing to the limit in \eqref{weakB} by \eqref{seqtrace}--\eqref{seqmeas} proves the claim. Rotational invariance passes to the limit.
\end{proof}

If \(f\) is bounded, then the flux \(g=\omega_0(Lh+\Phi_f)\) of the lifted deviation belongs to \(L^b(\partial B)\) for \(N<b<2N\) by \eqref{source}. The representation \eqref{trace-kernel} holds for this single solution with measure \(g\dd\sigma\). H\"older's inequality gives
\[
 \sup_\theta\int_{\partial B}|(G-G_\epsilon)(\theta,\eta)g(\eta)|\dd\sigma_\eta
 \le C\epsilon^{1-N/b}\|g\|_{L^b}.
\]
It follows that \(h\) has a continuous representative and \(H\in C(\overline B)\).

\subsection{Vanishing of the limiting measure}
Suppose that Theorem~\ref{lifted-main} fails. Reflecting in \(t\) if necessary, we obtain nontrivial pairs \((H_j,\mu_j)\) satisfying \eqref{weakB}, with \(H_j\) continuous up to a neighborhood of \(\widehat P_+\) and
\[
 |H_j(y)|\le C_j|y-\widehat P_+|^j,\qquad
 |y-\widehat P_+|<\epsilon_j.
\]
Since \(h_j=0\) would imply \(H_j=0\) and \(\mu_j=0\), we may normalize
\[
 (H_j,h_j,\mu_j)\longmapsto
 \frac{(H_j,h_j,\mu_j)}{\|h_j\|_{L^1_{\omega_0}}}.
\]
The equation, nonnegativity of \(\mu_j\) and the vanishing order are preserved. By Proposition~\ref{compact} a subsequence converges to a solution with
\begin{equation}\label{limitnorm}
 \int_{\partial B}\omega_0|h|\dd\sigma=1.
\end{equation}
Let \(V_j,v_j,\nu_j\) and \(V,v,\nu\) denote the Kelvin transforms of the sequence and its limit as in Lemma~\ref{Kelvin}. On every sufficiently small fixed half-ball, \eqref{seqtrace}--\eqref{seqmeas} imply
\begin{equation}\label{kelvinconvergence}
 V_j\to V\text{ in }L^1(B_R^+),\qquad
 v_j\to v\text{ in }L^1(B_R',S^{-1/2}\dd\Xi),\qquad
 \nu_j\rightharpoonup^*\nu\text{ locally}.
\end{equation}
Indeed, the local Jacobians and multipliers are bounded above and away from zero, and \(\omega_0\circ I=(\sqrt D/2)S^{-1/2}\). In particular,
\(\sup_j A_R(V_j,v_j)<\infty\). Radial convergence identifies \(h_j\) with the continuous boundary values on its cap. By Lemma~\ref{Kelvin},
\[
 V_j=O(\rho^j),\qquad v_j=O(S^j)
\]
near zero, with constants and neighborhoods depending on \(j\).

Fix \(0<\delta<1/4\), let \(R_*\) be as in Proposition~\ref{tests} for \(b=b_L\), and choose \(0<R<R_*\) in the region of \eqref{kelvinconvergence}. Proposition~\ref{moments} with \(a=a_L\) yields
\begin{equation}\label{uniformmomentseq}
 \int_{B_{R/2}'} S^{-n-2k}\dd\nu_j
 \le C_R(1+k)^{n/2+1}(R/2)^{-2k},\qquad j>2k+\delta.
\end{equation}
The constant \(C_R\) is independent of \(j,k\). Put \(m_j=\lfloor(j-1)/2\rfloor\), so that \(2m_j+\delta<j\). For fixed \(k\ge0\) and \(0<r<R/2\), we have \(m_j\ge k\) for all sufficiently large \(j\). Hence
\begin{equation*}\tag{\ref*{uniformmomentseq}a}\label{momentzero}
 \begin{aligned}
 \int_{B_r'} S^{-n-2k}\dd\nu_j
 &\le r^{2(m_j-k)}
      \int_{B_{R/2}'} S^{-n-2m_j}\dd\nu_j\\
 &\le C_R r^{-2k}(1+m_j)^{n/2+1}
       \left(\frac{2r}{R}\right)^{2m_j}
 \longrightarrow0 .
 \end{aligned}
\end{equation*}
Taking \(k=0\) and using lower semicontinuity on the open disk gives
\[
 0\le\nu(B_r')\le\liminf_{j\to\infty}\nu_j(B_r')
 \le r^n\liminf_{j\to\infty}\int_{B_r'}S^{-n}\dd\nu_j=0.
\]
Letting \(r\uparrow R/2\), we obtain
\begin{equation}\label{sourcedead}
 \nu=0\quad\text{on }B_{R/2}'.
\end{equation}
The convergence in \eqref{momentzero} requires no uniform control of the constants \(C_j\) or the radii \(\epsilon_j\).

\subsection{Local regularity and asymptotic behavior}
\begin{lemma}\label{localenergy}
Let \(V\in L^1_{\rm loc}\) up to the flat face of a half-ball be harmonic inside it, with weak trace \(v\in L^1_{\rm loc}(S^{-1/2}\dd\Xi)\) and weak normal flux \(g=a_Lv\) in the sense of \eqref{weakV} with no source. Then \(V\in H^1\) on a smaller half-ball around zero, and \(v\) coincides there with its Sobolev trace. In particular, the homogeneous Robin equation holds in the energy formulation.
\end{lemma}
\begin{proof}
Let \(W\) be the even extension of Lemma~\ref{layer}. Since \(a_L=O(S^{-1/2})\), \(g=a_Lv\in L^1_{\rm loc}\). Set
\[
 N=n+1,\qquad b=\frac{3N}{2},\qquad t=\frac{6N}{6N-5},
 \qquad \frac1{s_j}=1-\frac{j}{6N},\quad 0\le j\le3N.
\]
Then \(a_L\in L^b_{\rm loc}\) and \(|\Xi|^{1-N}\in L^t_{\rm loc}\), since \(b<2N\) and \((N-1)t<N\).
Choose concentric disks \(D_{3N}\Subset\cdots\Subset D_1\Subset D_0\) about zero in the region of \eqref{localtraceid}. On \(D_{j+1}\) the contribution from outside \(D_j\) is bounded by separation of the two boundaries. For \(j<3N\), Young's and H\"older's inequalities in \eqref{localtraceid} give
\[
 \begin{aligned}
 \|g\|_{L^{s_{j+1}}(D_{j+1})}
 &\le C_j\|a_L\|_{L^b(D_{j+1})}
       \big(1+\|g\|_{L^{s_j}(D_j)}\big),\\
 \frac1{s_{j+1}}&=\frac1{s_j}+\frac1t-1+\frac1b
 =\frac1{s_j}-\frac1{6N}.
 \end{aligned}
\]
Here \(1/s_j+1/t-1>0\). Since \(s_0=1\) and \(s_{3N}=2\), it follows that \(g\in L^2(D_{3N})\).

On a smaller full ball, the trace inequality gives
\[
 \left|\left\langle g\delta_{\{T=0\}},\phi\right\rangle\right|
 \le\|g\|_2\|\phi(\cdot,0)\|_2\le C\|g\|_2\|\nabla\phi\|_2,\qquad\phi\in H^1_0.
\]
By Lax--Milgram there is \(U_0\in H^1_0\) with
\(\Delta U_0=-2g\delta_{\{T=0\}}=\Delta W\). Weyl's lemma gives \(W-U_0\in C^\infty\) in the ball. Thus \(V\in H^1\) on a smaller half-ball \(B_r^+\). The local \(L^2\) convergence of slices to the Sobolev trace and their local \(L^1\) convergence to \(v\) in Lemma~\ref{layer} imply \(\tr V=v\). Testing the full-ball equation with the even extension of \(\phi\) gives
\[
 \int_{B_r^+}\nabla V\cdot\nabla\phi\dd x
 =\int_{B_r'}a_Lv\phi\dd\Xi
\]
for every \(\phi\in H^1(B_r^+)\) with zero curved trace, since its even extension belongs to \(H^1_0(B_r)\).
\end{proof}

By \eqref{sourcedead} and Lemma~\ref{localenergy}, choose \(0<r<R/2\) so the limit is an energy solution of
\begin{equation}\label{localhom}
 \Delta V=0\quad\text{in }B_{r}^+,\qquad
 -\partial_TV=a_L(S)v\quad\text{on }B_{r}'.
\end{equation}
By \eqref{analyticb}, \(a_L\in C^1((0,\infty))\) and
\[
 Sa_L'(S)=-a_L(S)+\frac{b_L'(\sqrt S)}{2\sqrt S},\qquad
 |a_L(S)|+S|a_L'(S)|\le CS^{-1/2}
\]
near zero, since \(b_L\) is analytic there with \(b_L(0)=0\). This is the potential bound of \cite[(3), arXiv version]{FallFelli} with \(\epsilon=1/2\).
In the notation of Fall and Felli, \(N=n+1>1\), the fractional order is \(1/2\), \(\kappa_{1/2}=1\), the Hardy coefficient is zero (strictly below \(\Lambda_{N,1/2}\)), and the nonlinear term vanishes. By \eqref{limitnorm} and unique continuation, \(V\) cannot vanish identically in \(B_{r}^+\).

Applying \cite[Theorem~4.1 and (38), arXiv version]{FallFelli} to \eqref{localhom}, we obtain a nonzero leading Neumann eigenfunction on the upper hemisphere. Its even reflection is an axisymmetric spherical harmonic. Thus its degree \(\ell\) and eigenvalue \(\mu_0\) satisfy
\[
 \ell=2k,\qquad \mu_0=\ell(\ell+n),\qquad
 -\frac n2+\sqrt{\frac{n^2}4+\mu_0}=2k .
\]
By \eqref{DirichletZeros} the equatorial value \(A_1\) is nonzero. With the normalization of Proposition~\ref{tests},
\begin{equation}\label{leadinglimit}
 \rho^{-2k}V(\rho\,\cdot)\longrightarrow A_1Q_{2k}(\theta_T)
 \qquad\text{in }L^2(\mathbb S^{n+1}_+).
\end{equation}
Here \(\theta_T\) is the last coordinate on the upper hemisphere. The case \(k=0\) is included.

\subsection{Completion of the proof}
Choose a nonnegative smooth radial \(\chi\) supported in \(\rho<r\), equal to one near zero. For each fixed \(k\) and all sufficiently large \(j\), \eqref{singid} gives
\begin{equation}\label{seqtest}
 \int\chi K_k\dd\nu_j=\int_{T=0}\chi v_j r_k-\int_{T>0}V_j\Delta(\chi K_k).
\end{equation}
By \eqref{testtrace} and \eqref{momentzero},
\[
 \left|\int\chi K_k\dd\nu_j\right|
 \le\tfrac32\|\chi\|_\infty
 \int_{B_{r}'} S^{-n-2k}\dd\nu_j\longrightarrow0.
\]
Since \(r_k\) is bounded by \eqref{testerror} and \(\Delta(\chi K_k)\) is bounded with support away from zero, \eqref{kelvinconvergence} gives
\begin{equation}\label{limtest}
 \int_{T=0}\chi vr_k-\int_{T>0}V\Delta(\chi K_k)=0,\qquad k=0,1,\ldots.
\end{equation}

Take the \(k\) furnished by \eqref{leadinglimit}. Let \(\eta_\epsilon(\rho)=\eta(\rho/\epsilon)\), with \(\eta=0\) for argument at most one and \(\eta=1\) for argument at least two. Test the homogeneous limiting problem against \(\chi\eta_\epsilon K_k\), and subtract \eqref{limtest}. The cutoff derivatives have disjoint supports for small \(\epsilon\), so
\begin{equation}\label{fluxzero}
 I_\epsilon:=\int_{\epsilon<\rho<2\epsilon,\,T>0}V\Delta(\eta_\epsilon K_k)\dd x
  =\int\chi(\eta_\epsilon-1)vr_k\dd\Xi\longrightarrow0 .
\end{equation}
Put \(V^0=A_1\rho^{2k}Q_{2k}(T/\rho)\) and recall
\(K_k^0=\rho^{-n-2k}Q_{2k}(T/\rho)\). By harmonicity and homogeneity,
\[
 \Delta(\eta_\epsilon K_k^0)
 =K_k^0\left(\eta_\epsilon''+\frac{n+1}{\rho}\eta_\epsilon'\right)
    +2\eta_\epsilon'\partial_\rho K_k^0
 =K_k^0\left(\eta_\epsilon''+\frac{1-n-4k}{\rho}\eta_\epsilon'\right).
\]
On \(A_\epsilon=\{T>0,\ \epsilon<\rho<2\epsilon\}\), polar integration gives
\begin{align*}
 I_\epsilon^0
 &:=\int_{A_\epsilon}V^0\Delta(\eta_\epsilon K_k^0)\dd x\\
 &=A_1\int_{\mathbb S^{n+1}_+}Q_{2k}^2\dd\theta
 \int_\epsilon^{2\epsilon}
 (\rho\eta_\epsilon''+(1-n-4k)\eta_\epsilon')\dd\rho\\
 &=-(n+4k)A_1\int_{\mathbb S^{n+1}_+}Q_{2k}^2\dd\theta\ne0,
\end{align*}
where \(\int_\epsilon^{2\epsilon}\rho\eta_\epsilon''\dd\rho
=-\int_\epsilon^{2\epsilon}\eta_\epsilon'\dd\rho=-1\).

By Cauchy--Schwarz and \eqref{leadinglimit},
\[
 \begin{aligned}
 \|V-V^0\|_{L^1(A_\epsilon)}
 &\le C\int_\epsilon^{2\epsilon}\rho^{n+1}
 \|(V-V^0)(\rho\,\cdot)\|_{L^2(\mathbb S^{n+1}_+)}\dd\rho\\
 &=\int_\epsilon^{2\epsilon}o(\rho^{n+1+2k})\dd\rho
 =o(\epsilon^{n+2+2k}),\\
 \|V\|_{L^1(A_\epsilon)}&=O(\epsilon^{n+2+2k}).
 \end{aligned}
\]
Since \(K_k^0\) and \(K_k-K_k^0\) are harmonic, the product rule and \eqref{testleading} yield on \(A_\epsilon\)
\[
 \begin{aligned}
 |\Delta(\eta_\epsilon K_k^0)|&\le C_k\epsilon^{-n-2k-2},\\
 |\Delta[\eta_\epsilon(K_k-K_k^0)]|
 &\le C_k\epsilon^{-n-2k-2+1/2-\delta}.
 \end{aligned}
\]
Consequently
\begin{align*}
 I_\epsilon-I_\epsilon^0&=\int_{A_\epsilon}(V-V^0)\Delta(\eta_\epsilon K_k^0)
 +\int_{A_\epsilon}V\Delta[\eta_\epsilon(K_k-K_k^0)]\\
 &=o(1)+O(\epsilon^{1/2-\delta}).
\end{align*}
This contradicts \eqref{fluxzero}. The cutoff \(\chi\) in \eqref{seqtest} is independent of \(j\), and we pass to the limit for each fixed \(k\ge0\). Hence \eqref{limtest} applies in particular to the index determined by \eqref{leadinglimit}. Thus \(p_*(n,L)\) is independent of the decay constants and the sizes of the neighborhoods. Finally, \(H=0\) implies \(h=0\) and hence \(\mu=0\) by \eqref{weakB}. This proves Theorem~\ref{lifted-main}. \qed

\section{Proof of Theorem~\ref{main} and further results}\label{sec:consequences}

\subsection{Proof of the main theorem and its consequences}
\begin{proof}
Take \(M=m(p_*(n,L))\). Lemma~\ref{polepositive} and Proposition~\ref{contact} give \(u(P_\sigma)>0\) and \(f(z,\tau(z))-c=O(|z|^M)\). By Propositions~\ref{averaged} and~\ref{upgrade}, \(H=U-c\) satisfies \eqref{weakB} and \eqref{vanish}. Theorem~\ref{lifted-main} yields \(H=0\) and \(\mu=0\). By \eqref{source} and the surface formula in Proposition~\ref{averaged},
\[
 0=C_n\mu(\partial B)
  =C_n\int_{\partial B}\omega_0\Phi_f\dd\sigma
  =\int_{\partial B_K}\Phi(f)\dd\sigma_H .
\]
Since \(\Phi\ge0\) with \(\Phi^{-1}(0)=\{c\}\), we have \(f=c\) almost everywhere. The right side of \eqref{weakH} vanishes, so Lemma~\ref{dilation} implies \(u\equiv c\).
\end{proof}
Corollary~\ref{smooth} follows at once from Theorem~\ref{main} and Lemma~\ref{commutator-regularity}.

\begin{corollary}\label{contactcriterion}
Let \(n\ge1\), \(q>1\) and \(\lambda>0\). Let \(u\) be a positive weak solution of \eqref{prob} with perimeter trace \(f\). Set \(c=\lambda^{1/(q-1)}\) and \(L=(q-1)\lambda\), and let \(p_*=p_*(n,L)\) be as in Theorem~\ref{lifted-main}. Suppose that for some \(\sigma\in\{-1,1\}\) and \(C>0\),
\[
 \big|f\big(z,\sigma\sqrt{1-|z|^4}\big)-c\big|\le C|z|^{m(p_*)}
\]
for \(d\sigma_H\)-almost every point on a cap about \(P_\sigma\), with \(m\) given by \eqref{morder}. Then \(u\equiv c\).
\end{corollary}
\begin{proof}
Proposition~\ref{upgrade} gives continuity and \eqref{vanish} for \(p=p_*\) without requiring differentiability of \(u\) at \(P_\sigma\). The conclusion follows from Theorem~\ref{lifted-main} as in the proof of Theorem~\ref{main}.
\end{proof}

The same conclusion follows if \(f_\sigma(z)=f(z,\tau(z))\) and \(|z|(f_\sigma^q-\lambda f_\sigma)\) admit polynomial expansions through degree \(m(p_*)\) with remainders \(o(|z|^{m(p_*)})\) and the constant term of \(f_\sigma\) is \(c\). Indeed, Lemma~\ref{parity} gives \(f_\sigma^q-\lambda f_\sigma=O(|z|^{m(p_*)})\), and \(qc^{q-1}-\lambda=L>0\).

\begin{corollary}\label{general}
Let \(g\in C^\infty((0,\infty))\) have a unique positive zero \(c\). Assume \(L=g'(c)>0\) and \(g(v)>L(v-c)\) for \(v>0\), \(v\ne c\). Suppose \(u\in W_H^{1,2}(B_K)\) is positive in \(B_K\) and satisfies \eqref{weakH} with \(f^q-\lambda f\) replaced by \(g(f)\), where \(f\) is the perimeter trace of \(u\), \(f>0\) almost everywhere and \(g(f)\in L^1(d\sigma_H)\). If \(u\in C_H^{m(p_*(n,L))}\) near one characteristic point \(P\) and \(u(P)>0\), then \(u\equiv c\).
\end{corollary}
\begin{proof}
For this proof put \(\Phi(v)=g(v)-L(v-c)\) for \(v>0\). By hypothesis,
\[
 0<f\le c+L^{-1}g(f)_+,\qquad
 0\le\Phi(f)\le |g(f)|+Lc .
\]
Thus \(f,\Phi(f)\in L^1(d\sigma_H)\), and the proof of Proposition~\ref{averaged} gives \eqref{weakB} with \(d\mu=\omega_0\av[\Phi(f)]\,d\sigma\).

Since \(u(P)>0\), the pointwise boundary law holds on a punctured cap by the proof of Lemma~\ref{patch}. Opposite directions as in Proposition~\ref{contact} give \(g(u(P))=0\), hence \(u(P)=c\). With \(m=m(p_*)\), Lemma~\ref{boundary-taylor} gives expansions through degree \(m\) for both \(g(f)\) and \(|z|g(f)=\operatorname{Re}(F_{\bar\alpha}u_\alpha)\). By Lemma~\ref{parity} and Taylor's formula,
\[
 g(f)=O(|z|^m),\qquad |f-c|\le 2L^{-1}|g(f)|,\qquad
 0\le\Phi(f)\le C|f-c|^2 .
\]
The iteration in Proposition~\ref{upgrade} yields \eqref{vanish}. By Theorem~\ref{lifted-main}, \(\mu=0\). The strict tangent inequality and \(f>0\) almost everywhere imply \(f=c\) almost everywhere as in Theorem~\ref{main}. Lemma~\ref{dilation} concludes the proof.
\end{proof}

\subsection{An estimate for the number of negative nodal domains}
On the space of axisymmetric harmonic functions in \(H^1(B)\), consider the quotient
\[
 \mathcal Q(v)=\frac{\int_B|\nabla v|^2\dd x}{\int_{\partial B}\omega_0v^2\dd\sigma}.
\]
Let \(N=n+1\). For \(N<b<2N\), \(\omega_0\in L^b(\partial B)\) and
\[
 \|v\|_{L^2_{\omega_0}}\le
 \|\omega_0\|_{L^b}^{1/2}\|v\|_{L^{2b/(b-1)}(\partial B)},\qquad
 \frac{2b}{b-1}<\frac{2N}{N-1}.
\]
The weighted trace embedding is therefore compact. By the trace and boundary Poincar\'e inequalities and \(\omega_0\ge1/2\),
\[
 \|\nabla v\|_{L^2(B)}^2+\|v\|_{L^2_{\omega_0}}^2
 \asymp\|v\|_{H^1(B)}^2 .
\]
With the induced inner product, the denominator defines a compact positive self-adjoint operator. Its kernel is trivial by uniqueness of harmonic extension. Its eigenvalues \(\kappa\) correspond to weighted Steklov eigenvalues \(\sigma=\kappa^{-1}-1\). Write
\[
 0=\sigma_0<\sigma_1\le\sigma_2\le\cdots,\qquad
 N_n^<(L)=\#\{j:\sigma_j<L\},
\]
counting multiplicities.

\begin{proposition}\label{nodal}
If a positive weak solution has bounded trace \(f\), then its lifted deviation \(H\) is continuous on \(\overline B\), and the number of connected components of \(\{H<0\}\) in \(B\) is at most \(N_n^<(L)\). Moreover \(N_n^<(L)\le C(n)(1+L^3)\).
\end{proposition}
\begin{proof}
By Proposition~\ref{averaged} and the continuity result at the end of Subsection~\ref{sec:compact}, \(H\in H^1(B)\cap C(\overline B)\). Let \(D_1,\ldots,D_m\) be distinct components of \(\{H<0\}\). Each is rotation invariant since the orbits are connected. The truncations \((-H-\epsilon)_+\mathbf1_{D_i}\) vanish locally near \(\partial D_i\cap B\), so dominated convergence gives
\[
 \begin{aligned}
 (-H-\epsilon)_+\mathbf1_{D_i}
 &\longrightarrow v_i:=(-H)\mathbf1_{D_i}\quad\text{in }H^1(B),\\
 \nabla v_i&=-\mathbf1_{D_i}\nabla H\quad\text{a.e. in }B.
 \end{aligned}
\]
Since the \(D_i\) are pairwise disjoint,
\[
 \nabla v_i\cdot\nabla v_j=0\quad\text{a.e. in }B\qquad(i\ne j).
\]
At a boundary point with \(h<0\), the intersection of \(B\) with a small ball is connected and contained in \(\{H<0\}\). At points with \(h\ge0\) all \(v_i\) tend to zero. Thus the continuous boundary values \(w_i=\tr v_i\) satisfy
\[
 h w_i=-w_i^2,\qquad w_iw_j=0\ \ (i\ne j)\qquad\text{on }\partial B.
\]
Since \(f\) is bounded, \(\omega_0(Lh+\Phi_f)\in L^2(\partial B)\). By the trace inequality the lifted identity extends to \(H^1(B)\) tests. Taking \(v_i\) gives
\[
 \int_B|\nabla v_i|^2\dd x
 =L\int_{\partial B}\omega_0w_i^2\dd\sigma
 -\int_{\partial B}\omega_0\Phi_f w_i\dd\sigma .
\]
If \(w_i=0\) almost everywhere, then \(v_i=0\), contrary to \(H<0\) in \(D_i\). By Jensen's inequality,
\[
 h_0=c-w_i<c,\qquad \Phi_f\ge\Phi(h_0)>0
 \quad\text{a.e. on }\{w_i>0\}.
\]
For any nonzero vector \((d_1,\ldots,d_m)\) it follows that
\[
 L\int_{\partial B}\omega_0\Big(\sum d_iw_i\Big)^2\dd\sigma
 -\int_B\Big|\nabla\sum d_iv_i\Big|^2\dd x
  =\sum d_i^2\int_{\partial B}\omega_0\Phi_f w_i\dd\sigma>0 .
\]
Let \(u_i\) be the harmonic extension of \(w_i\). By uniqueness each \(u_i\) is axisymmetric. The disjoint nonzero traces are linearly independent, and the Dirichlet principle gives
\[
 \int_B\left|\nabla\sum d_i u_i\right|^2\dd x
 \le\int_B\left|\nabla\sum d_i v_i\right|^2\dd x
 < L\int_{\partial B}\omega_0\left(\sum d_iw_i\right)^2\dd\sigma .
\]
By finite-dimensional compactness and the min--max principle,
\[
 \sigma_{m-1}\le
 \max_{0\ne v\in\operatorname{span}\{u_1,\ldots,u_m\}}\mathcal Q(v)<L,
 \qquad m\le N_n^<(L).
\]

For the counting estimate take \(b=3N/2\). Since
\[
 \frac{b-1}{2b}=\frac13\cdot\frac12+\frac23\cdot\frac{N-1}{2N},
\]
H\"older's inequality, interpolation and the trace inequality yield
\[
 \int_{\partial B}\omega_0v^2\dd\sigma
 \le C(n)\left(\int_{\partial B}v^2\dd\sigma\right)^{1/3}
 \left(\int_B|\nabla v|^2\dd x+
       \int_{\partial B}v^2\dd\sigma\right)^{2/3}.
\]
Restrict to traces orthogonal in \(L^2(\partial B)\) to the zonal harmonics of degrees \(0,\ldots,\ell-1\), \(\ell\ge1\). This subspace has codimension \(\ell\). By the ordinary Steklov spectrum on \(B\),
\[
 E\ge \ell A,\qquad E=\int_B|\nabla v|^2\dd x,\qquad A=\int_{\partial B}v^2\dd\sigma .
\]
Therefore
\[
 \int_{\partial B}\omega_0v^2\dd\sigma
 \le C(n)A^{1/3}(E+A)^{2/3}
 \le C(n) E \ell^{-1/3}(1+\ell^{-1})^{2/3}.
\]
Thus \(\mathcal Q(v)\ge c(n)\ell^{1/3}\) for \(v\ne0\) in this subspace. By the max--min principle,
\[
 \sigma_\ell\ge c(n)\ell^{1/3},\qquad
 N_n^<(L)\le C(n)(1+L^3).
\]
\end{proof}

\end{document}